\documentclass[11pt]{article}
\usepackage[T1]{fontenc}
\usepackage{lmodern}
\usepackage[english]{babel}
\usepackage[margin=1in]{geometry}
\usepackage{amsmath,amssymb,amsthm,mathtools,color}
\usepackage{float}
\usepackage{tikz}
\usepackage{graphicx}
\usepackage{subcaption}
\usepackage[numbers,sort&compress]{natbib}
\usepackage[hidelinks]{hyperref}
\hypersetup{pdftitle={Maxwell equations with second-harmonic generation: finite element analysis},
 pdfauthor={Ansh Desai and Peter Monk}}
\numberwithin{equation}{section}
\newtheorem{theorem}{Theorem}[section]
\newtheorem{lemma}[theorem]{Lemma}
\newtheorem{proposition}[theorem]{Proposition}
\newtheorem{corollary}[theorem]{Corollary}
\theoremstyle{remark}
\newtheorem{remark}[theorem]{Remark}
\newcommand{\R}{\mathbb R}
\newcommand{\C}{\mathbb C}
\newcommand{\curl}{\operatorname{curl}}
\newcommand{\divv}{\operatorname{div}}
\newcommand{\Div}{\operatorname{Div}}
\newcommand{\tr}{\operatorname{t}}
\newcommand{\norm}[1]{\|#1\|}
\newcommand{\chiTwo}{\chi^{(2)}}
\newcommand{\compactembed}{\mathrel{\overset{\mathrm c}{\hookrightarrow}}}

\title{Analysis of a N\'{e}d\'{e}lec Finite Element Method for\\
Maxwell's Equations with Second-Harmonic Generation}
\author{Ansh Desai\footnote{Department of Mathematics, University of Chicago,
Chicago, IL 60637. E-mail: \href{mailto:ansh@uchicago.edu}{ansh@uchicago.edu}.}
\and Peter Monk\footnote{Department of Mathematical Sciences, University of
Delaware, Newark, DE 19716. E-mail: \href{mailto:monk@udel.edu}{monk@udel.edu}.}}
\date{}
\begin{document}
\maketitle
\begin{abstract}
When high-intensity light, for example from lasers, interacts with matter, the nonlinear polarization
of the material can generate light at new frequencies. In second-harmonic
generation, a quadratic polarization couples the electric field at the
fundamental frequency to a field at twice that frequency. In this paper, we analyze a
N\'ed\'elec finite element method for the resulting pair of Maxwell equations
on a bounded domain. We assume a smooth boundary to obtain the necessary $W^{1,p}$
regularity of the continuous fields used in the analysis, with $3<p\leq6$.  
The principal difficulty in the analysis is to control the quadratic
terms in the curl-conforming finite element space. For this purpose, we prove $L^p$ bounds for the discrete linear Maxwell equation, and hence can apply a fixed point argument for boundary data sufficiently small relative to the susceptibility to verify the existence of a discrete solution and derive its approximation properties. These include quasi-optimality in $H(\rm curl)$, and convergence rates in $L^p$, $L^\infty$, and $H(\rm curl)$. We include numerical experiments to illustrate the predicted order of convergence and explore extensions to more general problems, including polyhedral/non-smooth domains and scattering by a bounded nonlinear object.
\end{abstract}

\section{Introduction}
\label{sec:introduction}
Nonlinear optical phenomena can occur when a high-intensity light interacts with a suitable material. In this case, the polarization of the medium is no longer a linear function of the field in the medium. Expanding the polarization as a Taylor series in the electric field, the lowest order 
nonlinear model arises from the quadratic term in this expansion. In the frequency domain this gives rise to second-harmonic generation (SHG) or frequency doubling.  In particular,  an
electromagnetic field at angular frequency $\omega$ produces a field at angular frequency
$2\omega$. A quadratic electric polarization provides the coupling:
products of the fundamental field drive the second harmonic, while
interaction between the two fields contributes to the polarization at
the fundamental frequency. For more discussion of modeling nonlinear optical phenomena see~\cite{powers}.

We consider the coupled time-harmonic
Maxwell model studied by Assylbekov and Zhou
\cite{AssylbekovZhou2021}, with prescribed tangential electric fields on
the boundary of a bounded domain. Our aim is to justify its approximation
by standard N\'{e}d\'{e}lec curl conforming elements~\cite{Nedelec1980}  and to estimate both the spatial
error and the error from solving the nonlinear equations by iteration. 

Key to our estimates are $L^p$ stability and error estimates for the
linear finite element problem. 
For the Maxwell scattering problem with a bounded scatterer, piecewise constant permittivity and constant
permeability, Bao, Li and Zhou~\cite{BaoLiZhou2008} use the local interface estimate of
Bao, Minut and Zhou~\cite{BMZ03} to prove a global $L^{p}$ estimate for the electric field (and $W^{1,p}$ for the magnetic field) solution of the Maxwell source problem allowing for a jump in the permittivity~\cite[Theorems~2-3]{BaoLiZhou2008}. They apply these estimates
to a simplified SHG model in which the fundamental field drives the
second harmonic and evolves independently of 
the higher harmonic
\cite[Theorem~5]{BaoLiZhou2008}. Their analysis treats the continuous problem, not the finite element discretization.

For the prescribed tangential boundary data considered here, we use
the linear Maxwell estimates of Assylbekov and Zhou
\cite[Theorems~3.1-3.2]{AssylbekovZhou2021Kerr} and their small-data
existence theorem for the fully coupled SHG system
\cite[Theorem~1]{AssylbekovZhou2021}.
These results provide solutions in $W^{1,p}$ for $3<p\le6$, where
the quadratic terms can be estimated using the Banach algebra
property of $W^{1,p}(\Omega)$. 

The susceptibility in this model is a real vector $\chiTwo$, and the
two polarizations have the forms
$\chiTwo(\overline E_1\cdot E_2)$ and
$\chiTwo(E_1\cdot E_1)$. This is a simplification of a general
second-order susceptibility tensor, whose components couple each pair
of electric-field components separately. The vector form reduces the
number of material coefficients while retaining the coupling between
the two frequencies. Our estimates can also be extended to allow frequency dependent electromagnetic parameters.  Provided the continuous theory of \cite{AssylbekovZhou2021} can be extended, we expect that quadratic tensor
polarizations with complex $W^{1,\infty}$ coefficients could also be analyzed.

A similar problem occurs for Helmholtz models of nonlinear behavior.  
This problem can arise by considering the optical problem in one dimension  \cite{DobsonBao} or in a simplified 3D optical model~\cite{Cakoni3D}.  In nonlinear acoustics, a prescribed fundamental wave drives a Helmholtz
equation for the second harmonic~\cite[Eq.~(5.2)]{AcostaUhlmann}.
The conforming approximation of the nonlinear Helmholtz system was analyzed by us~\cite{DM26}, and for
continuous interior penalty finite elements by Jiang and Li~\cite{jiang2026}.  These studies do not carry over 
directly to the nonlinear Maxwell system.  
The main difficulty is that a N\'{e}d\'{e}lec finite element field need
not belong to $W^{1,p}$: its tangential components agree across element
faces, but its normal component may jump. The Banach algebra property \eqref{eq:continuous-product} used in the continuous analysis therefore does not apply directly to curl conforming discrete fields. We
instead prove an $L^p$ stability estimate for the linear edge element
problem, uniformly in the mesh size. A coefficient-weighted scalar
estimate controls the discrete gradient component. The remaining
component is compared with an $H^1$ field with the same curl. Our $L^p$ theory (Theorems \ref{thm:discrete-Lp} and~\ref{thm:Ritz}) is independent of the nonlinear problem and could be applied, for example, to help 
analyze third-harmonic problems. 

The results of Assylbekov and Zhou
\cite{AssylbekovZhou2021}, which provide the theoretical basis for our analysis,
are proved for a smooth bounded domain occupied by the nonlinear material.  We face the difficulty that we either work with a smooth domain which complicates the basic finite element estimates that we need, or we work on a polyhedral domain that simplifies finite element theory.  In the latter case we would need to verify that
the analysis of \cite{AssylbekovZhou2021} can be extended to polyhedral domains.  While there are polyhedral domains (for example, a cube) where this is possible, an extension to a wide class of polyhedra seems difficult.
So we elect to analyze the problem on a smooth domain, with the attendant problem of meshing such a domain and developing the finite element theory.

The paper proceeds as follows.  In Section~\ref{sec:continuous} we describe the model problem, define notation and 
summarize results from~\cite{AssylbekovZhou2021}. In Section~\ref{sec:discretization} we define the mapped N\'ed\'elec 
finite element space used in this study, and derive an estimate for the linear finite element problem underlying the SHG model.  Then in Section~\ref{sec:lp-bridge} we derive some $L^p$ estimates for the finite elements, and for the solution of the linear problem.  The main results are in Section~\ref{subsec:nonlinear-analysis} where we use the 
foregoing theory to prove existence of a solution to the finite element problem, and finally our main theorem which is an error estimate for the nonlinear problem.  We present some numerical results in Section~\ref{sec:num}
that probe some of the assumptions of the theory.
They are computed using a superparametric fit of the boundary rather than the conforming  elements analyzed here due to limitations of the software platform that we use.  Then in Section~\ref{sec:conc} we discuss the results here and comment on possible directions for further work.

\section{The continuous SHG problem}\label{sec:continuous}
Let $\Omega\subset\R^3$ be a bounded domain with smooth boundary
$\partial\Omega$, and let $\nu$ denote its outward unit normal. We write $i=\sqrt{-1}$.
Standard complex-valued Lebesgue and Sobolev spaces such as $L^p(\Omega;\C)$ and $W^{1,p}(\Omega;\C)$, or $L^p(\Omega;\C^3)$ and $W^{1,p}(\Omega;\C^3)$,
will be used for scalar or vector quantities as appropriate. Throughout,
we fix $3<p\le6$. For complex vectors, we use the bilinear dot product
$u\cdot v:=\sum_{\ell=1}^3u_\ell v_\ell$ and the $L^2$ inner product
\(
 (u,v):=\int_\Omega u\cdot\overline v\,dx.
\)
Here, and in the rest of the paper, the overbar denotes complex
conjugation. 

For any normed space $Y$, the norm of a pair $(u_1,u_2)\in Y\times Y$ is the sum of its components:
$\norm{(u_1,u_2)}_Y:=\norm{u_1}_Y+\norm{u_2}_Y$.
We first collect the spaces used in the upcoming analysis. The energy space for the
electric field and the space used for the recovered magnetic field are
\begin{align*}
 H(\curl;\Omega)
 &:=\{u\in L^2(\Omega;\C^3):\curl u\in L^2(\Omega;\C^3)\},\\
 H(\divv;\Omega)
 &:=\{u\in L^2(\Omega;\C^3):\divv u\in L^2(\Omega;\C)\},
\end{align*}
where the derivatives are understood in the sense of distributions.
Their graph norms are
\[
 \norm u_{H(\curl)}^2:=\norm u_{L^2}^2+\norm{\curl u}_{L^2}^2,
 \qquad
 \norm u_{H(\divv)}^2:=\norm u_{L^2}^2+\norm{\divv u}_{L^2}^2.
\]
Writing $\Div$ for the surface divergence on $\partial\Omega$, define
the tangential trace space~\cite{colton+kress}
\[
 H^{-1/2}(\Div;\partial\Omega)
 :=\{f\in H^{-1/2}(\partial\Omega;\C^3):
       f\cdot\nu=0,\ \Div f\in H^{-1/2}(\partial\Omega;\C)\},
\]
with norm
\[
 \norm f_{H^{-1/2}(\Div;\partial\Omega)}
 :=\norm f_{H^{-1/2}(\partial\Omega)}
       +\norm{\Div f}_{H^{-1/2}(\partial\Omega)}.
\]
For smooth fields, the rotated tangential trace is
$\tr(u):=\nu\times u|_{\partial\Omega}$. It extends continuously from
$H(\curl;\Omega)$ to $H^{-1/2}(\Div;\partial\Omega)$; see
\cite{colton+kress,Monk2003}. An important subspace of $H(\curl; \Omega)$ in our analysis is
\[
 H_0(\curl;\Omega):=\{u\in H(\curl;\Omega):\tr(u)=0\}.
\]

The domain is filled with a medium
having electric permittivity $\varepsilon$
and magnetic permeability $\mu$, which are possibly complex-valued. The nonlinear interactions of the medium are described using a real second-order susceptibility
vector denoted
$\chiTwo$. We assume
\begin{equation}
 \varepsilon,\mu\in C^1(\overline\Omega;\C),\qquad
 \operatorname{Re}\varepsilon\ge\varepsilon_0>0,\qquad
 \operatorname{Re}\mu\ge\mu_0>0,\qquad
 \chiTwo\in C^1(\overline\Omega;\R^3).
 \label{eq:material-assumptions}
\end{equation}
In particular, $\varepsilon,\mu,\varepsilon^{-1},\mu^{-1}\in
W^{1,\infty}(\Omega;\C)$.
We fix the angular frequency of the fundamental mode $\omega>0$ and assume that, for $j=1,2$, the homogeneous linear Maxwell problem with zero data has the following uniqueness:
\begin{equation}
 \left.
 \begin{aligned}
  &u,H\in H(\curl;\Omega),\qquad \tr(u)=0,\\
  &\curl u-ij\omega\mu H=0,\qquad
    \curl H+ij\omega\varepsilon u=0
 \end{aligned}
 \right\}
 \quad\Longrightarrow\quad u=H=0.
 \label{eq:nonresonance}
\end{equation}
The equations in \eqref{eq:nonresonance} are understood in the sense
of distributions.
Note that the excluded frequencies form a discrete set; see
\cite[Lemma~1]{AssylbekovZhou2021}.

The electromagnetic field in $\Omega$ is driven from the boundary by tangential vector fields $f_1$ and $f_2$ defined on
$\partial\Omega$. Let $E_1,H_1$ denote the electric and magnetic fields at frequency $\omega$,
and let $E_2,H_2$ denote the corresponding fields at frequency $2\omega$.
Following \cite{AssylbekovZhou2021}, these fields satisfy the  nonlinear coupled Maxwell system:
\begin{align}
 \curl E_1-i\omega\mu H_1&=0,&
 \curl H_1+i\omega\varepsilon E_1
             +i\omega\chiTwo(\overline E_1\cdot E_2)&=0\quad\text{in }\Omega,
 \label{eq:SHG-first}\\
 \curl E_2-2i\omega\mu H_2&=0,&
 \curl H_2+2i\omega\varepsilon E_2
             +2i\omega\chiTwo(E_1\cdot E_1)&=0\quad\text{in }\Omega,
 \label{eq:SHG-second}\\
 \tr(E_1)&=f_1,&\tr(E_2)&=f_2\quad\text{on }\partial\Omega.
 \label{eq:SHG-boundary}
\end{align}
In particular, $E_1\cdot E_1$ need not equal $|E_1|^2$.
We shall show that standard edge finite elements can be used to
approximate the solution of this problem.

The continuous SHG theory requires more regularity than the energy
space alone provides. Following \cite{AssylbekovZhou2021}, we use
\begin{align*}
 W_{\Div}^{1,p}(\Omega)
 &:=\{u\in W^{1,p}(\Omega;\C^3):
       \Div(\tr(u))\in W^{1-1/p,p}(\partial\Omega;\C)\},\\
 TW_{\Div}^{1-1/p,p}(\partial\Omega)
 &:=\{f\in W^{1-1/p,p}(\partial\Omega;\C^3):
       f\cdot\nu=0,\ \Div f\in W^{1-1/p,p}(\partial\Omega;\C)\},
\end{align*}
with norms
\begin{align*}
 \norm u_{W_{\Div}^{1,p}}
 &:=\norm u_{W^{1,p}(\Omega)}
        +\norm{\Div(\tr(u))}_{W^{1-1/p,p}(\partial\Omega)},\\
 \norm f_{TW_{\Div}^{1-1/p,p}}
 &:=\norm f_{W^{1-1/p,p}(\partial\Omega)}
        +\norm{\Div f}_{W^{1-1/p,p}(\partial\Omega)}.
\end{align*}
The prescribed tangential electric fields satisfy
$f_1,f_2\in TW_{\Div}^{1-1/p,p}(\partial\Omega)$, and we write
\[
 \norm f_{\partial,p}:=
 \norm{f_1}_{TW_{\Div}^{1-1/p,p}}
       +\norm{f_2}_{TW_{\Div}^{1-1/p,p}}.
\]

\subsection{Continuous estimates}

The first equations in \eqref{eq:SHG-first} and
\eqref{eq:SHG-second} give
\begin{equation}
 H_j=(ij\omega)^{-1}\mu^{-1}\curl E_j,\qquad j=1,2,
 \label{eq:magnetic-recovery}
\end{equation}
and substitution into the remaining equations gives the electric formulation
\begin{align}
 \curl(\mu^{-1}\curl E_1)-\omega^2\varepsilon E_1
 &=\omega^2\chiTwo(\overline E_1\cdot E_2)
       &&\text{in }\Omega,
 \label{eq:SHG-first-2}\\
 \curl(\mu^{-1}\curl E_2)-4\omega^2\varepsilon E_2
 &=4\omega^2\chiTwo(E_1\cdot E_1)
       &&\text{in }\Omega,
 \label{eq:SHG-second-2}
\end{align}
with the boundary conditions \eqref{eq:SHG-boundary}. 

A key role is played by the solution operator for the linear Maxwell
problem with sources and boundary data. Proceeding in the usual way to obtain an $H({\rm curl};\Omega)$ variational formulation of the linear Maxwell problem, for \( u,v\in H(\curl;\Omega)\), define the sesquilinear forms
\begin{equation}
 a_j(u,v):=(\mu^{-1}\curl u,\curl v)-(j\omega)^2(\varepsilon u,v),\qquad j=1,2.
 \label{eq:sesquilinear-form}
\end{equation}
Then, it follows that $a_j$ is bounded with
\begin{equation}
 |a_j(u,v)|\le (\norm{\mu^{-1}}_{L^\infty}+j^2\omega^2\norm\varepsilon_{L^\infty})\norm u_{H(\curl)}\norm v_{H(\curl)}.
 \label{eq:form-boundedness}
\end{equation}

For fixed $j$, $F\in L^2(\Omega;\C^3)$, and
$g\in H^{-1/2}(\Div;\partial\Omega)$, the continuous linear problem
is to find $u\in H(\curl;\Omega)$ with $\tr(u)=g$ such that
\begin{equation}
a_j(u,v)=(F,v)\qquad\forall\:v\in H_0(\curl;\Omega).
 \label{eq:continuous-linear}
\end{equation}
Under \eqref{eq:material-assumptions} and \eqref{eq:nonresonance},
well-posedness of \eqref{eq:continuous-linear}  follows  from
\cite[Theorems~1.1-1.2]{Assylbekov2016Maxwell} (see also \cite[Ch. 4]{Monk2003} in the case of real coefficients). In particular,  for $F\in L^2(\Omega;\C^3)$ and $g=0$, we have a unique solution such that:
\begin{equation}
 \norm u_{H(\curl)}\le C\norm F_{L^2}.
 \label{eq:continuous-energy-estimate}
\end{equation}

For $F\in W^{1,p} (\Omega;\C^3)$ and
$g=f_j\in TW_{\Div}^{1-1/p,p}(\partial\Omega)$, the solution of
\eqref{eq:continuous-linear} satisfies
\begin{equation}
 \norm u_{W^{1,p}}+\norm{\curl u}_{W^{1,p}}
 \le C\bigl(\norm{f_j}_{TW_{\Div}^{1-1/p,p}}+\norm F_{W^{1,p}}\bigr).
 \label{eq:continuous-regularity}
\end{equation}
To see this, \cite[Lemma~1]{AssylbekovZhou2021} treats the homogeneous-source
problem with trace $f_j$, while \cite[Lemma~2]{AssylbekovZhou2021}
treats the zero-trace problem with electric source $F/(ij\omega)$ and
magnetic source zero. The required source bounds follow from
\[
 \norm F_{L^p}+\norm{\divv F}_{L^p}
 +\norm{\nu\cdot F}_{W^{1-1/p,p}(\partial\Omega)}
 \le C\norm F_{W^{1,p}}.
\]
Adding these two solutions gives the $W^{1,p}$ bounds for $u$ and $H$;
then $\curl u=ij\omega\mu H$ and $\mu\in W^{1,\infty}$ give
\eqref{eq:continuous-regularity}.

It is not straightforward to give an $H({\rm curl};\Omega)$ based variational formulation of (\ref{eq:SHG-first-2})-(\ref{eq:SHG-second-2}) because of the quadratic nonlinearity.  Indeed, for arbitrary fields in $H(\curl;\Omega)$, the quadratic terms in
\eqref{eq:SHG-first-2}-\eqref{eq:SHG-second-2} need not belong to
$L^2$. We therefore first use the more regular continuous solutions
provided by the contraction argument of
\cite[Theorem~1]{AssylbekovZhou2021}.
Let $E^0:=(E_1^0,E_2^0)$ solve
\begin{equation}
 \tr(E_j^0)=f_j,\qquad
 a_j(E_j^0,v)=0\quad\forall\:v\in H_0(\curl;\Omega),\qquad j=1,2.
 \label{eq:continuous-initial}
\end{equation}
For $n\ge0$, define $E^{n+1}$ by $\tr(E_j^{n+1})=f_j$ and
\begin{align}
 a_1(E_1^{n+1},v)&=\omega^2(\chiTwo(\overline E_1^n\cdot E_2^n),v),
 \label{eq:continuous-picard-first}\\
 a_2(E_2^{n+1},v)&=4\omega^2(\chiTwo(E_1^n\cdot E_1^n),v),
 \label{eq:continuous-picard-second}
\end{align}
for all $v\in H_0(\curl;\Omega)$. 
 
The following result produces the continuous theory for small data solutions from~\cite{AssylbekovZhou2021} but now with the explicit inclusion of the dependence on $\chiTwo$ and the uniform bounds needed in our
finite element analysis.

\begin{theorem}
\label{thm:continuous-small-data}
There are constants $c,C>0$, independent of $\chiTwo$
and $f$, such that if
\begin{equation}
\label{eq:deltac}
     \norm f_{\partial,p}\le\delta_c
 :=\frac{c}{1+\norm{\chiTwo}_{W^{1,\infty}}},
\end{equation}
then \eqref{eq:SHG-first}-\eqref{eq:SHG-boundary} have a solution
\(
 (E_1,H_1,E_2,H_2)\in(W_{\Div}^{1,p}(\Omega))^4.
\)
The electric field $E:=(E_1,E_2)$ is unique in the ball
$\norm E_{W^{1,p}}\le C\norm f_{\partial,p}$.
The Picard iterates converge to $E$ in $(W^{1,p}(\Omega;\C^3))^2$, and
\begin{equation}
 \begin{aligned}
 &\sum_{j=1}^2
   \bigl(\norm{E_j}_{W^{1,p}}+\norm{\curl E_j}_{W^{1,p}}\bigr)
 +\sup_{n\ge0}\sum_{j=1}^2
   \bigl(\norm{E_j^n}_{W^{1,p}}+\norm{\curl E_j^n}_{W^{1,p}}\bigr)
 \le C\norm f_{\partial,p}.
 \end{aligned}
 \label{eq:uniform-continuous-regularity}
\end{equation}
\end{theorem}
\begin{proof}
We use the iteration in \cite[proof of Theorem~1]{AssylbekovZhou2021}
and track its dependence on the susceptibility. Since $p>3$, the
embedding $W^{1,p}(\Omega)\hookrightarrow L^\infty(\Omega)$ and the
product rule give the Banach algebra property
\begin{equation}
 \norm{uv}_{W^{1,p}}
 \lesssim \norm u_{W^{1,p}}\norm v_{W^{1,p}},
 \qquad u,v\in W^{1,p}(\Omega;\C).
 \label{eq:continuous-product}
\end{equation}
Applying the product rule also to $\chiTwo$ gives
\begin{equation}
 \norm{\chiTwo(u\cdot v)}_{W^{1,p}}
 \lesssim \norm{\chiTwo}_{W^{1,\infty}}
          \norm u_{W^{1,p}}\norm v_{W^{1,p}},
 \qquad u,v\in W^{1,p}(\Omega;\C^3).
 \label{eq:continuous-polarization-product}
\end{equation}

Let $C_b$ be a constant for the linear estimate
\eqref{eq:continuous-regularity} that's valid at both frequencies. Applying
this estimate to \eqref{eq:continuous-initial} gives
\[
 \sum_{j=1}^2\bigl(\norm{E_j^0}_{W^{1,p}}
                  +\norm{\curl E_j^0}_{W^{1,p}}\bigr)
 \le C_b\norm f_{\partial,p}.
\]
For the iteration equations
\eqref{eq:continuous-picard-first}-\eqref{eq:continuous-picard-second},
we also use \eqref{eq:continuous-polarization-product} to obtain
\[
 \sum_{j=1}^2\bigl(\norm{E_j^{n+1}}_{W^{1,p}}
                  +\norm{\curl E_j^{n+1}}_{W^{1,p}}\bigr)
 \le C_b\norm f_{\partial,p}
    +C_N\norm{\chiTwo}_{W^{1,\infty}}\norm{E^n}_{W^{1,p}}^2.
\]
Here $C_N$ can be chosen uniformly for the two quadratic products
and their differences below. Both $C_b$ and $C_N$ are independent
of $\chiTwo$ and $f$.

For the constants in the theorem, take $C:=4C_b$ and choose
$0<c\le1$ so that $8C_NC_b c\le\tfrac12$. By \eqref{eq:deltac},
\begin{equation}
 8C_NC_b\norm{\chiTwo}_{W^{1,\infty}}\norm f_{\partial,p}
 \le 8C_NC_b c\le\tfrac12.
 \label{eq:continuous-data-smallness}
\end{equation}
Induction in the preceding estimate now gives
\[
 \sup_{n\ge0}\sum_{j=1}^2
 \bigl(\norm{E_j^n}_{W^{1,p}}+\norm{\curl E_j^n}_{W^{1,p}}\bigr)
 \le 2C_b\norm f_{\partial,p}.
\]

For $n\ge1$, subtract
\eqref{eq:continuous-picard-first}-\eqref{eq:continuous-picard-second}
at steps $n$ and $n-1$. The traces cancel, and the two differences
on the right-hand side can be written as
\[
 \begin{aligned}
 \overline{E_1^n}\cdot E_2^n
   -\overline{E_1^{n-1}}\cdot E_2^{n-1}
 &=\overline{(E_1^n-E_1^{n-1})}\cdot E_2^n
   +\overline{E_1^{n-1}}\cdot(E_2^n-E_2^{n-1}),\\
 E_1^n\cdot E_1^n-E_1^{n-1}\cdot E_1^{n-1}
 &=(E_1^n+E_1^{n-1})\cdot(E_1^n-E_1^{n-1}).
 \end{aligned}
\]
Thus \eqref{eq:continuous-regularity}, followed by
\eqref{eq:continuous-polarization-product} applied to these
expansions, gives
\begin{align*}
 \norm{E^{n+1}-E^n}_{W^{1,p}}
 &\le C_b\omega^2
 \norm{\chiTwo\bigl(\overline{E_1^n}\cdot E_2^n
              -\overline{E_1^{n-1}}\cdot E_2^{n-1}\bigr)}_{W^{1,p}}\\
 &\qquad\qquad\qquad +4C_b\omega^2
 \norm{\chiTwo\bigl(E_1^n\cdot E_1^n
              -E_1^{n-1}\cdot E_1^{n-1}\bigr)}_{W^{1,p}}\\
 &\le C_N\norm{\chiTwo}_{W^{1,\infty}}
       \bigl(\norm{E^n}_{W^{1,p}}+\norm{E^{n-1}}_{W^{1,p}}\bigr)
       \norm{E^n-E^{n-1}}_{W^{1,p}}\\
 &\le 4C_NC_b\norm{\chiTwo}_{W^{1,\infty}}\norm f_{\partial,p}
       \norm{E^n-E^{n-1}}_{W^{1,p}}\\
 &\le \tfrac12\norm{E^n-E^{n-1}}_{W^{1,p}},
\end{align*}
where the last line uses the induction bound and
\eqref{eq:continuous-data-smallness}.

Summing the increments gives $E^n\to E$ in
$(W^{1,p}(\Omega;\C^3))^2$. By \eqref{eq:continuous-polarization-product}, each quadratic source
converges in $W^{1,p}(\Omega;\C^3)$ to the corresponding source
evaluated at $E$. Since the boundary data are fixed,
\eqref{eq:continuous-regularity} then shows that $E$ solves the
electric equations with the prescribed traces and that
$\curl E_j^n\to\curl E_j$ in $W^{1,p}(\Omega;\C^3)$ for $j=1,2$.
The induction bound therefore holds for $E$ as well. Adding the bound
for $E$ to the one for the iterates gives
\eqref{eq:uniform-continuous-regularity} with $C=4C_b$. With $H_j$ recovered by \eqref{eq:magnetic-recovery},
the linear boundary and source results of
\cite[Lemmas~1-2]{AssylbekovZhou2021} give
$E_j,H_j\in W_{\Div}^{1,p}(\Omega)$.

Finally, let $U,V$ be solutions with the same prescribed traces and
$\norm U_{W^{1,p}},\norm V_{W^{1,p}}\le C\norm f_{\partial,p}$.
Subtracting their equations gives the same zero-trace problem as
above, with the products evaluated at $U$ and $V$. Hence
\begin{align*}
 \norm{U-V}_{W^{1,p}}
 &\le C_N\norm{\chiTwo}_{W^{1,\infty}}
       \bigl(\norm U_{W^{1,p}}+\norm V_{W^{1,p}}\bigr)
       \norm{U-V}_{W^{1,p}}\\
 &\le 8C_NC_b\norm{\chiTwo}_{W^{1,\infty}}\norm f_{\partial,p}
       \norm{U-V}_{W^{1,p}}
 \le \tfrac12\norm{U-V}_{W^{1,p}},
\end{align*}
by $C=4C_b$ and \eqref{eq:continuous-data-smallness}. Thus $U=V$.
\end{proof}

The limiting fields given in Theorem~\ref{thm:continuous-small-data}
belong to $W^{1,p}(\Omega;\C^3)$ and hence to
$L^\infty(\Omega;\C^3)$. Their quadratic sources in \eqref{eq:SHG-first-2}-\eqref{eq:SHG-second-2} therefore belong to $L^2$.
Testing these equations
against $v_1,v_2\in H_0(\curl;\Omega)$ therefore gives
\begin{align}
 a_1(E_1,v_1)
 &=\omega^2(\chiTwo(\overline E_1\cdot E_2),v_1),
 \label{eq:continuous-weak-first}\\
 a_2(E_2,v_2)
 &=4\omega^2(\chiTwo(E_1\cdot E_1),v_2).
 \label{eq:continuous-weak-second}
\end{align}
We use these identities for the regular solution when comparing
the continuous and discrete equations. We use \eqref{eq:continuous-weak-first}-\eqref{eq:continuous-weak-second}
to define the finite element approximation. This is permissible since the mapped polynomials are piecewise smooth on each element, and hence the quadratic nonlinearities are well defined for finite element 
functions.

\section{Analysis of the finite element method}\label{sec:discretization}
 This section is devoted to describing the conforming finite element we suggest for this problem.  We first describe the spaces and their approximation
properties, and then establish stability of the linear problem used
at each Picard step.  The analysis follows a rather standard path but provides new estimates due to the use of the spaces on curvilinear elements.

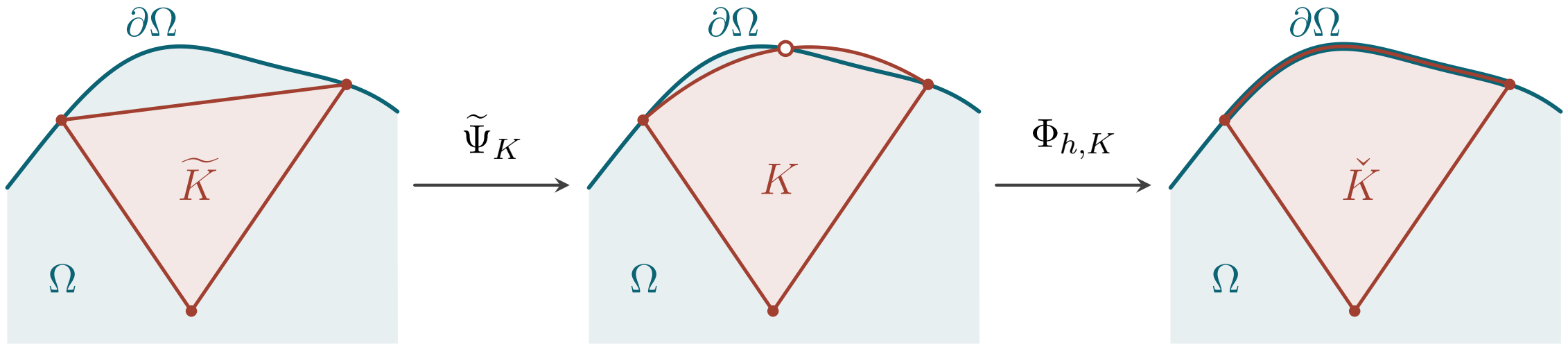
\begin{figure}[htbp]
  \centering
  \begin{tikzpicture}[
      x=1cm,y=1cm,line cap=round,line join=round,>=stealth,
      declare function={
        eltX(\t)=0.52+2.72*\t;
        eltQuad(\t)=0.54+0.34*\t+2.05*\t*(1-\t);
        eltExact(\t)=eltQuad(\t)+0.125*sin(360*\t);
      }]
    \definecolor{geomTeal}{HTML}{0B6374}
    \definecolor{geomBrick}{HTML}{A14030}
    \tikzset{
      true boundary/.style={draw=geomTeal,line width=1.1pt},
      element edge/.style={draw=geomBrick,line width=.95pt},
      map arrow/.style={->,draw=black!75,line width=.8pt},
    }
    \foreach \panel/\shift/\element in
      {1/0/{\widetilde K},2/5.55/{K},3/11.10/{\check K}} {
      \begin{scope}[xshift=\shift cm]
        \coordinate (A) at ({eltX(0)},{eltExact(0)});
        \coordinate (B) at ({eltX(1)},{eltExact(1)});
        \coordinate (C) at (1.76,-1.28);
        \fill[geomTeal!10]
          plot[variable=\t,domain=-.19:1.18,samples=85]
            ({eltX(\t)},{eltExact(\t)})
          -- ({eltX(1.18)},-1.59) -- ({eltX(-.19)},-1.59) -- cycle;
        \ifcase\panel\relax
        \or \def\topedge{-- (B)}
        \or \def\topedge{plot[variable=\t,domain=0:1,samples=45]
                                      ({eltX(\t)},{eltQuad(\t)})}
        \or \def\topedge{plot[variable=\t,domain=0:1,samples=65]
                                      ({eltX(\t)},{eltExact(\t)})}
        \fi
        \path[fill=geomBrick!12] (A) \topedge -- (C) -- cycle;
        \draw[true boundary]
          plot[variable=\t,domain=-.19:1.18,samples=85]
            ({eltX(\t)},{eltExact(\t)});
        \ifnum\panel=3
                  \draw[true boundary,line width=2.4pt] (A) \topedge;
        \fi
        \draw[element edge] (A) \topedge -- (C) -- cycle;
        \foreach \vertex in {A,B,C}
          \fill[geomBrick] (\vertex) circle[radius=1.55pt];
        \ifnum\panel=2
          \draw[draw=geomBrick,fill=white,line width=.9pt]
            ({eltX(.5)},{eltQuad(.5)}) circle[radius=1.85pt];
        \fi
        \node[font=\large,text=geomBrick] at (1.82,-.02) {$\element$};
        \node[text=geomTeal] at (.53,-.97) {$\Omega$};
        \node[text=geomTeal,anchor=south,inner sep=1pt]
          at (1.38,1.30) {$\partial\Omega$};
      \end{scope}
    }
    \draw[map arrow] (3.89,-.08) -- node[above=3pt] {$\widetilde\Psi_K$} (5.37,-.08);
    \draw[map arrow] (9.44,-.08) -- node[above=3pt] {$\Phi_{h,K}$} (10.92,-.08);
  \end{tikzpicture}
  \caption{The geometry of an element with one edge on the boundary. For simplicity we show a two dimensional cartoon. The straight element
    $\widetilde K$, the isoparametric element $K$, and the exact element
    $\check K$ have the same vertices. In the quadratic example shown in the
    middle, the upper edge also meets $\partial\Omega$ at the open circle.
    The upper edge of $\check K$ lies on $\partial\Omega$ throughout.
    The composition of the two arrows is $\Psi_h|_{\widetilde K}$.}
  \label{fig:boundary-element-maps}
\end{figure}

\subsection{The N\'{e}d\'{e}lec approximation}\label{sec:ned}
Fix $k\ge1$. We define the finite element spaces on $\Omega$ itself.
To describe their element maps, we start with a straight tetrahedral
mesh, form the degree-$k$ isoparametric elements of \cite{Lenoir},
and lift these elements to $\Omega$ as in \cite[Section~2]{LiQiuXieYu}.
We use the geometric notation of the latter reference.

Let $\widetilde{\mathcal K}_h$ be the underlying shape-regular,
quasi-uniform mesh of closed straight tetrahedra, with boundary
vertices on $\partial\Omega$. We assume that this mesh satisfies the
local topological assumptions of \cite[Section~6]{EGPV26}. Its mesh
size and the polyhedral domain it covers are given by
\[
 h:=\max_{\widetilde K\in\widetilde{\mathcal K}_h}
       \operatorname{diam}(\widetilde K),\qquad
 \widetilde\Omega_h:=\operatorname{int}\!\left(
       \bigcup_{\widetilde K\in\widetilde{\mathcal K}_h}\widetilde K\right).
\]
In particular, $\partial\widetilde\Omega_h$ consists of the planar
boundary faces of the straight mesh.

Let
\[
 \widehat K:=\{\widehat x\in\R^3:\widehat x_i\ge0,\ 
                \widehat x_1+\widehat x_2+\widehat x_3\le1\}
\]
be the reference tetrahedron. Each straight element
$\widetilde K\in\widetilde{\mathcal K}_h$ is the image of $\widehat K$
under an orientation-preserving affine map $F_{\widetilde K}$.
The isoparametric construction gives a polynomial map $F_K$ of
degree at most $k$ from the same reference tetrahedron onto
$K:=F_K(\widehat K)$, with $K$ and $\widetilde K$ having the same
vertices. Denote the collection of isoparametric elements by
$\mathcal K_h$. The corresponding domain and the map from each
straight element to its isoparametric element are
\[
 \Omega_h:=\operatorname{int}\!\left(\bigcup_{K\in\mathcal K_h}K\right),
 \qquad
 \widetilde\Psi_K:=F_K\circ F_{\widetilde K}^{-1}:\widetilde K\to K.
\]
For $k=1$, $F_K=F_{\widetilde K}$ and $\Omega_h=\widetilde\Omega_h$.

To obtain the mesh of $\Omega$, let
$\Phi_h:\overline\Omega_h\to\overline\Omega$ be the homeomorphism of
\cite[Section~2 and Lemma~3.1]{LiQiuXieYu}. With
$\Phi_{h,K}:=\Phi_h|_K$ and $\check K:=\Phi_h(K)$, the exact mesh is
$\check{\mathcal K}_h:=\{\check K:K\in\mathcal K_h\}$. We shall use
two maps onto $\check K$, one from the reference tetrahedron and one
from the straight element:
\begin{equation}
 \check F_K:=\Phi_{h,K}\circ F_K:\widehat K\to\check K,
 \qquad
 \Psi_h|_{\widetilde K}:=\check F_K\circ F_{\widetilde K}^{-1}:
                          \widetilde K\to\check K.
 \label{eq:exact-mesh-maps}
\end{equation}
The restrictions $\Psi_h|_{\widetilde K}$ agree on shared faces and
define a homeomorphism
$\Psi_h:\overline{\widetilde\Omega_h}\to\overline\Omega$.
The exact reference map $\check F_K$ need not be polynomial.

Since $\Psi_h|_{\widetilde K}=\Phi_{h,K}\circ\widetilde\Psi_K$,
parts~(2) and~(4) of \cite[Lemma~3.1]{LiQiuXieYu} give uniform
bounds for the elementwise derivatives of $\Psi_h$ and $\Psi_h^{-1}$
through order two. In particular, $\check F_K=\Psi_h\circ F_{\widetilde K}$
and the fact that $F_{\widetilde K}$ is affine give
\[
 \norm{D^2\check F_K}_{L^\infty(\widehat K)}
 \le \norm{D^2\Psi_h}_{L^\infty(\widetilde K)}
                  \norm{DF_{\widetilde K}}^2
 \le Ch^2.
\]
Together with the affine scaling estimates, this gives
\begin{equation}
 \det D\check F_K\simeq h^3,\qquad
 \norm{D\check F_K}_{L^\infty}\le Ch,\qquad
 \norm{(D\check F_K)^{-1}}_{L^\infty}\le Ch^{-1},\qquad
 \norm{D^2\check F_K}_{L^\infty}\le Ch^2.
 \label{eq:element-maps}
\end{equation}
The norms in \eqref{eq:element-maps} are taken on $\widehat K$, and
the constants are independent of the element and of $h$.
Quasi-uniformity allows us to use the global mesh size $h$ here and
in the pullback bounds \eqref{eq:reference-pullback-bounds}. We use
this uniform scaling in the global inverse estimate
\eqref{eq:inverse-estimate}. Throughout the analysis, all integrals
are evaluated on the exact domain $\Omega$.

We now define the scalar Lagrange space and the N\'ed\'elec edge
space on the exact mesh. For an element, face, or edge $S$, let
$\mathcal P_m(S)$ denote the polynomials of total degree at most $m$
and $\widetilde{\mathcal P}_m(S)$ the homogeneous polynomials of
degree $m$. The scalar reference space is $\mathcal P_k(\widehat K)$.
For the edge space we use the first-family N\'ed\'elec element of
order $k-1$ \cite{Nedelec1980}. With $\widehat x$ denoting the
coordinate vector on $\widehat K$, its reference space is given by
\[
 {\cal S}_k:=\{u\in[\widetilde{\mathcal P}_k(\widehat K)]^3:
                  \widehat x\cdot u(\widehat x)=0\},\qquad
 \widehat N_{k-1}:=[\mathcal P_{k-1}(\widehat K)]^3\oplus{\cal S}_k.
\]
Using the scalar pullback for $S_h$ and the covariant Piola pullback
for $V_h$, we obtain
\begin{equation}
 \begin{split}
 S_h&:=\{q\in H^1(\Omega;\C):
       q\circ\check F_K\in\mathcal P_k(\widehat K)
       \text{ for every }K\in\mathcal K_h\},\\
 V_h&:=\{v\in H(\curl;\Omega):
       D\check F_K^T(v\circ\check F_K)\in\widehat N_{k-1}
       \text{ for every }K\in\mathcal K_h\}.
 \end{split}
 \label{eq:mapped-spaces}
\end{equation}
Since $q\circ\check F_K=(q\circ\Phi_h)\circ F_K$, the scalar space
$S_h$ is precisely the lifted space in
\cite[Eqs.~(2.2)-(2.3)]{LiQiuXieYu}. We write
\[
 S_h^0:=S_h\cap H_0^1(\Omega;\C),\qquad
 V_h^0:=V_h\cap H_0(\curl;\Omega)
\]
for the subspaces with zero scalar and tangential trace, respectively.
For $q\in S_h$, the chain rule gives
\[
 D\check F_K^T((\nabla q)\circ\check F_K)
 =\widehat\nabla(q\circ\check F_K)
 \in[\mathcal P_{k-1}(\widehat K)]^3\subset\widehat N_{k-1}.
\]
Thus $\nabla S_h\subset V_h$, and a scalar function with zero trace
has a gradient with zero tangential trace, so $\nabla S_h^0\subset V_h^0$.

For the interpolation estimates below, we also use the
Raviart-Thomas space on the reference tetrahedron \cite{Nedelec1980},
\[
 \widehat{RT}_{k-1}:=[\mathcal P_{k-1}(\widehat K)]^3
                  +\widehat x\,\widetilde{\mathcal P}_{k-1}(\widehat K).
\]
Let $\widehat I$ and $\widehat J$ denote the canonical interpolants
onto $\widehat N_{k-1}$ and $\widehat{RT}_{k-1}$, respectively.
The edge interpolant $\widehat I$ matches the tangential moments
against $\mathcal P_{k-1}$ on each edge, the tangential vector
moments against $[\mathcal P_{k-2}]^2$ on each face, and the interior
moments against $[\mathcal P_{k-3}]^3$. The Raviart-Thomas
interpolant $\widehat J$ matches the normal moments against
$\mathcal P_{k-1}$ on each face and the interior moments against
$[\mathcal P_{k-2}]^3$. In both cases moments of negative degree are
omitted. These moments determine the interpolants uniquely on
sufficiently smooth fields; see \cite[Sections~5.4-5.5]{Monk2003}.

For $u\in W^{1,p}(\Omega;\C^3)$, define $I_hu\in V_h$ elementwise by
\[
 D\check F_K^T((I_hu)\circ\check F_K)
 :=\widehat I\bigl(D\check F_K^T(u\circ\check F_K)\bigr).
\]
The common tangential moments on element interfaces give a conforming
edge field.  We prove the following inverse and interpolation estimates:

\begin{theorem}
\label{prop:interpolation-inverse}
For $u,\curl u\in W^{1,p}(\Omega;\C^3)$,
\begin{align}
 \norm{u-I_hu}_{H(\curl)}+\norm{u-I_hu}_{L^p}
 &\le Ch\bigl(\norm u_{W^{1,p}}+\norm{\curl u}_{W^{1,p}}\bigr),
 \label{eq:edge-interpolation}\\
 \norm{u-I_hu}_{L^\infty}
 &\le Ch^{1-3/p}\norm u_{W^{1,p}}.
 \label{eq:edge-interpolation-max}
\end{align}
The $L^p$ interpolation estimate holds for every
$u\in W^{1,p}(\Omega;\C^3)$:
\begin{equation}
 \norm{u-I_hu}_{L^p}\le Ch\norm u_{W^{1,p}}.
 \label{eq:edge-interpolation-field}
\end{equation}
Moreover, for $v_h\in V_h$, and therefore also for $v_h\in\nabla S_h$,
\begin{equation}
 \norm{v_h}_{L^s}\le Ch^{-3(1/r-1/s)}\norm{v_h}_{L^r},
 \qquad 1\le r\le s\le\infty.
 \label{eq:inverse-estimate}
\end{equation}
\end{theorem}
\begin{proof}
Since $p>3$, the reference embedding
$W^{1,p}(\widehat K)\hookrightarrow C^0(\widehat K)$ makes all the
interpolation moments bounded on $W^{1,p}(\widehat K)$.
For $\widehat z,\widehat w\in W^{1,p}(\widehat K;\C^3)$, set
$z_{\widehat K}:=|\widehat K|^{-1}
\int_{\widehat K}\widehat z$.
Both interpolants reproduce constants, so 
\[
 \begin{aligned}
 \norm{\widehat z-\widehat I\widehat z}_{L^p}
 +\norm{\widehat z-\widehat I\widehat z}_{L^\infty}
 &\le C\norm{\widehat z-z_{\widehat K}}_{W^{1,p}}
 \le C|\widehat z|_{W^{1,p}},\\
 \norm{\widehat w-\widehat J\widehat w}_{L^p}
 &\le C|\widehat w|_{W^{1,p}},
 \end{aligned}
\]
where $|\widehat w|_{W^{1,p}}$ denotes the $(1,p)$ seminorm.
Here the norms are on $\widehat K$.
Note that the standard discrete de Rham diagram property of 
edge and Raviart-Thomas spaces (\cite{Monk2003}) gives $\widehat\curl\widehat I\widehat z
 =\widehat J\widehat\curl\widehat z$ 

For $B:=D\check F_K$, set
\[
 \widehat u:=B^T(u\circ\check F_K),\qquad
 \widehat w:=(\det B)B^{-1}((\curl u)\circ\check F_K).
\]
The covariant Piola identity gives
$\widehat\curl\widehat u=\widehat w$.
The product and chain rules, together with \eqref{eq:element-maps}, give
\begin{equation}
 |\widehat u|_{W^{1,p}(\widehat K)}
       \le Ch^{2-3/p}\norm u_{W^{1,p}(\check K)},\qquad
 |\widehat w|_{W^{1,p}(\widehat K)}
       \le Ch^{3-3/p}\norm{\curl u}_{W^{1,p}(\check K)}.
 \label{eq:reference-pullback-bounds}
\end{equation}
For the bound on $\widehat w$, the matrix $(\det B)B^{-1}$ consists
of quadratic minors of $B$. Its norm is therefore $O(h^2)$ and
its derivative with respect to $\widehat x$ is $O(h^3)$, since
$\norm B_{L^\infty}\le Ch$ and
$\norm{D_{\widehat x}B}_{L^\infty}\le Ch^2$.
Transforming the reference errors back gives
\begin{align}
 \norm{u-I_hu}_{L^p(\check K)}
       &\le Ch\norm u_{W^{1,p}(\check K)},
 \label{eq:local-edge-field}\\
 \norm{u-I_hu}_{L^\infty(\check K)}
       &\le Ch^{1-3/p}\norm u_{W^{1,p}(\check K)},
 \label{eq:local-edge-Linfty}\\
 \norm{\curl(u-I_hu)}_{L^p(\check K)}
       &\le Ch\norm{\curl u}_{W^{1,p}(\check K)}.
 \label{eq:local-edge-curl}
\end{align}
Summing the $p$th powers in \eqref{eq:local-edge-field} and
\eqref{eq:local-edge-curl}, and using
$L^p(\Omega)\hookrightarrow L^2(\Omega)$, proves
\eqref{eq:edge-interpolation} and \eqref{eq:edge-interpolation-field}.
For \eqref{eq:edge-interpolation-max}, use \eqref{eq:local-edge-Linfty}:
\[
 \norm{u-I_hu}_{L^\infty(\Omega)}
 =\max_{\check K\in\check{\mathcal K}_h}
            \norm{u-I_hu}_{L^\infty(\check K)}
 \le Ch^{1-3/p}\norm u_{W^{1,p}(\Omega)}.
\]
Finally, for
$\widehat v_h:=B^T(v_h\circ\check F_K)\in\widehat N_{k-1}$,
finite-dimensional norm equivalence and \eqref{eq:element-maps} give
\[
 \norm{v_h}_{L^s(\check K)}
 \le Ch^{3/s-1}\norm{\widehat v_h}_{L^s(\widehat K)}
 \le Ch^{3/s-1}\norm{\widehat v_h}_{L^r(\widehat K)}
 \le Ch^{3/s-3/r}\norm{v_h}_{L^r(\check K)}.
\]
For $s<\infty$, sum the $s$th powers and use
\[
 \left(\sum_{\check K}\norm{v_h}_{L^r(\check K)}^s\right)^{1/s}
 \le\left(\sum_{\check K}\norm{v_h}_{L^r(\check K)}^r\right)^{1/r}
 =\norm{v_h}_{L^r(\Omega)}.
\]
For $s=\infty$, take the largest local bound and use
$\norm{v_h}_{L^r(\check K)}\le\norm{v_h}_{L^r(\Omega)}$.
This proves \eqref{eq:inverse-estimate}.
\end{proof}

The boundary moments of $I_hu$ depend only on $\tr(u)$. We define
$f_{j,h}:=\tr(I_hu)$ using any $W^{1,p}$ field with trace $f_j$.
The result is independent of the chosen extension. Such a field is available by extension of $f_j\times \nu$ by the Sobolev trace theorem, since $\nu\times (f_j\times \nu)=f_j$. The boundary moments are therefore independent of the extension.

The discrete finite element problem corresponding to \eqref{eq:continuous-weak-first}-\eqref{eq:continuous-weak-second} is to find $E_{1,h},E_{2,h}\in V_h$
such that
\begin{align}
 a_1(E_{1,h},v_h)&=\omega^2
       (\chiTwo(\overline E_{1,h}\cdot E_{2,h}),v_h),
 \label{eq:discrete-first}\\
 a_2(E_{2,h},v_h)&=4\omega^2
       (\chiTwo(E_{1,h}\cdot E_{1,h}),v_h),
 \label{eq:discrete-second}\\
 \tr(E_{j,h})&=f_{j,h},\qquad j=1,2,
 \label{eq:discrete-boundary}
\end{align}
for every $v_h\in V_h^0$.

\begin{remark}
\label{rem:counterexample}
N\'{e}d\'{e}lec fields have matching tangential components across interior
faces, but their normal components may jump. They therefore need not
belong to $W^{1,p}(\Omega)$, so the Banach algebra property
\eqref{eq:continuous-product} does not apply to the discrete fields.
Moreover, an $H(\curl)$ bound alone is not sufficient.
To see this, let $\varphi_h\in S_h^0$ be a vertex hat function,
piecewise linear on the reference elements, at an interior vertex.
Its support has volume comparable to $h^3$, and its gradient has
size comparable to $h^{-1}$ on that support. Thus
\[
 \norm{\nabla\varphi_h}_{L^r}\simeq h^{3/r-1},\qquad
 v_h:=h^{-1/2}\nabla\varphi_h\in V_h^0,\qquad \curl v_h=0.
\]
It follows that
\[
 \norm{v_h}_{H(\curl)}\simeq1,\qquad
 \norm{v_h}_{L^r}\simeq h^{3/r-3/2},\qquad
 \norm{v_h\cdot v_h}_{L^2}
       =\norm{v_h}_{L^4}^2\simeq h^{-3/2}.
\]
Here $v_h$ is real, and $3/r=0$ when $r=\infty$.
Hence neither a uniform $L^\infty$ bound nor a uniform $L^2$ product
bound follows from the $H(\curl)$ norm. This is why additional
$L^p$ estimates are needed.
\end{remark}

\subsection{Stability of the linear finite element problem}
Analysis of the finite element SHG problem rests on estimates for the linear non-homogeneous Maxwell problem.  We now provide the needed estimates. Note that bounds on the curl of a field do not control the gradient component of an 
edge element. We shall separate that component using scalar projections, and
compare the remaining field with a more regular continuous field.
This comparison is the main step in the stability argument below.

For $F\in L^2(\Omega;\C^3)$, let
$\varphi\in H_0^1(\Omega;\C)$ and $\varphi_h\in S_h^0$ solve
\begin{equation}
 \begin{aligned}
 (\nabla\varphi,\nabla q)&=(F,\nabla q)
       &&\forall\,q\in H_0^1(\Omega),\\
 (\nabla\varphi_h,\nabla q_h)&=(F,\nabla q_h)
       &&\forall\,q_h\in S_h^0.
 \end{aligned}
 \label{eq:unweighted-projections}
\end{equation}
Define $PF:=\nabla\varphi$ and $P_hF:=\nabla\varphi_h$. Our next result proves stability of the gradient projections.
\begin{lemma}
\label{lem:gradient-projections}
The projections $P$ and $P_h$ are  $L^2$-orthogonal onto
$\nabla H_0^1(\Omega)$ and $\nabla S_h^0$, respectively.
For sufficiently small $h$ and every $F\in L^p(\Omega;\C^3)$,
\begin{equation}
 \norm{PF}_{L^p}+\norm{P_hF}_{L^p}
 \le C\norm F_{L^p},
 \label{eq:gradient-projections}
\end{equation}
where $C$ is independent of $h$.
\end{lemma}

\begin{proof}
The orthogonality assertions follow directly from
\eqref{eq:unweighted-projections}.
The first equation in \eqref{eq:unweighted-projections} is the weak
Dirichlet problem $-\Delta\varphi=-\divv F$. The scalar regularity
estimate recalled in \cite[proof of Lemma~3.8]{LiQiuXieYu} gives
\[
 \norm{\varphi}_{W^{1,p}}\le C\norm F_{L^p}.
\]
To transfer this bound to $\varphi_h$, subtract the two equations
in \eqref{eq:unweighted-projections}:
\[
 (\nabla(\varphi-\varphi_h),\nabla q_h)=0
 \qquad\forall\,q_h\in S_h^0.
\]
The scalar space in \eqref{eq:mapped-spaces} agrees with
\cite[Eq.~(2.3)]{LiQiuXieYu}, so $\varphi_h$ is the modified
Ritz projection of $\varphi$ defined in \cite[Eq.~(3.44)]{LiQiuXieYu}.
Their Lemma~3.16 therefore gives, for sufficiently small $h$,
\[
 \norm{\varphi_h}_{W^{1,p}}
 \le C\norm{\varphi}_{W^{1,p}}
 \le C\norm F_{L^p}.
\]
Since $PF=\nabla\varphi$ and $P_hF=\nabla\varphi_h$,
these bounds prove \eqref{eq:gradient-projections}.
\end{proof}
We need projections that are bounded in $L^r$ for $r=2,p$.
For each straight tetrahedron $\widetilde K$, let $es(\widetilde K)$
be the union of all tetrahedra sharing at least one vertex with
$\widetilde K$. Let $es^2(\widetilde K)$ be the union of
$es(\widetilde T)$ over those same tetrahedra $\widetilde T$.
\begin{lemma}
\label{lem:local-Lr}
Let $\widetilde X_h$ denote either $\widetilde S_h^0$ or $\widetilde V_h^0$ on the straight
mesh $\widetilde{\mathcal K}_h$, and let $\widetilde\pi_h : L^2(\widetilde\Omega_h)\to\widetilde X_h$
be linear. For $\widetilde K\in\widetilde{\mathcal K}_h$ let $\omega_{\widetilde K}=es^2(\tilde{K})$, and suppose that
\begin{equation}\label{eq:local-L2}
  \|\widetilde\pi_h v\|_{L^2(\widetilde K)} \le C_{\mathrm{loc}}\,\|v\|_{L^2(\omega_{\widetilde K})}
  \qquad \forall\, \widetilde K\in\widetilde{\mathcal K}_h,\ v\in L^2(\widetilde\Omega_h).
\end{equation}
Then, for every $2\le r\le\infty$ and $v\in L^r(\widetilde\Omega_h)$,
\begin{equation}\label{eq:global-Lr}
  \|\widetilde\pi_h v\|_{L^r(\widetilde\Omega_h)} \le C\,\|v\|_{L^r(\widetilde\Omega_h)},
\end{equation}
where $C$ depends only on $C_{\mathrm{loc}}$, $k$ and the shape regularity of
$\widetilde{\mathcal K}_h$. In particular, $C$ is independent of $h$ and of the domain
$\widetilde\Omega_h$.
\end{lemma}

\begin{proof}
Fix $\widetilde K$ and set $h_{\widetilde K}:=\operatorname{diam}\widetilde K$. The restriction
$(\widetilde\pi_h v)|_{\widetilde K}$ is the affine (for edge fields, covariant affine)
image of an element of a fixed finite-dimensional space on $\widehat K$. Since
$\|DF_{\widetilde K}\|\,\|DF_{\widetilde K}^{-1}\|$ is bounded by shape regularity, the standard
inverse estimate gives
\[
  \|\widetilde\pi_h v\|_{L^r(\widetilde K)} \le C\,h_{\widetilde K}^{3/r-3/2}\,
  \|\widetilde\pi_h v\|_{L^2(\widetilde K)} .
\]
Shape regularity also gives $|\omega_{\widetilde K}|\le C h_{\widetilde K}^3$. Hence, by
\eqref{eq:local-L2} and H\"older's inequality for $r\ge 2$,
\[
  \|\widetilde\pi_h v\|_{L^r(\widetilde K)}
  \le C\,h_{\widetilde K}^{3/r-3/2}\,|\omega_{\widetilde K}|^{1/2-1/r}\,\|v\|_{L^r(\omega_{\widetilde K})}
  \le C\,\|v\|_{L^r(\omega_{\widetilde K})}.
\]
For $r=\infty$, take the maximum over $\widetilde K$. For $r<\infty$, raise this to the
power $r$ and sum over $\widetilde K$. Each point of $\widetilde\Omega_h$ lies in at most
$N$ patches $\omega_{\widetilde K}$, with $N$ depending only on shape regularity, so
$\sum_{\widetilde K}\|v\|_{L^r(\omega_{\widetilde K})}^r\le N\|v\|_{L^r(\widetilde\Omega_h)}^r$.
This proves \eqref{eq:global-Lr}.
\end{proof}

Now we can prove the existence of projections defined
on functions in $L^r$.
Unlike the canonical
interpolants, these projections can be applied without assuming that
edge traces exist. Their commutation with gradients will allow us to
use the continuous decomposition inside the finite element spaces.

\begin{lemma}
\label{lem:commuting}
For sufficiently small $h$, there are projections $\pi_h^0 : L^2(\Omega)\to S_h^0$ and
$\pi_h^1 : L^2(\Omega;\mathbb C^3)\to V_h^0$ such that, for every $2\le r\le\infty$,
\begin{equation}\label{eq:commuting-projections}
  \|\pi_h^m v\|_{L^r}\le C\|v\|_{L^r},\quad m\in\{0,1\},
  \qquad
  \pi_h^1\nabla q=\nabla\pi_h^0 q,\quad q\in H^1_0(\Omega).
\end{equation}
If $r\in\{2,p\}$ and $v\in W^{1,r}(\Omega;\mathbb C^3)$ has $t(v)=0$, then
\begin{equation}\label{eq:projection-approximation}
  \|v-\pi_h^1 v\|_{L^r}\le Ch\|v\|_{W^{1,r}}.
\end{equation}
All constants are independent of $h$.
\end{lemma}

\begin{proof}
We apply
\cite[Theorems~6.2-6.3]{EGPV26} on the straight mesh with
$\Gamma=\partial\widetilde\Omega_h$ and polynomial index $k-1$.
Theorem~6.2 gives the lowest-order projections when $k=1$, and
Theorem~6.3 gives the higher-order projections when $k\ge2$.
The resulting linear projections
$\widetilde\pi_h^0:L^2(\widetilde\Omega_h)\to\widetilde S_h^0$ and
$\widetilde\pi_h^1:L^2(\widetilde\Omega_h;\mathbb C^3)\to\widetilde V_h^0$
satisfy the local bound \eqref{eq:local-L2}, with $C_{\mathrm{loc}}$
depending only on $k$ and the shape regularity of
$\widetilde{\mathcal K}_h$, and commute with the gradient:
$\widetilde\pi_h^1\nabla\widetilde q
=\nabla\widetilde\pi_h^0\widetilde q$ for
$\widetilde q\in H^1_0(\widetilde\Omega_h)$.
Lemma~\ref{lem:local-Lr} therefore shows that both projections are
bounded on $L^r(\widetilde\Omega_h)$ for every $2\le r\le\infty$,
uniformly in $h$.

With the pullbacks $T_h^0q:=q\circ\Psi_h$ and
$T_h^1v:=D\Psi_h^T(v\circ\Psi_h)$, set
$\pi_h^m:=(T_h^m)^{-1}\widetilde\pi_h^m T_h^m$.
The uniform bounds for $D\Psi_h$, $D\Psi_h^{-1}$ and $\det D\Psi_h$
make $T_h^m$ and $(T_h^m)^{-1}$ bounded on $L^r$, uniformly in $h$,
which gives the first estimate in \eqref{eq:commuting-projections}.
Since $T_h^0$ maps $S_h^0$ onto $\widetilde S_h^0$ and $T_h^1$ maps
$V_h^0$ onto $\widetilde V_h^0$, each $\pi_h^m$ is a projection.
The chain rule gives $T_h^1\nabla q=\nabla T_h^0q$ and
$(T_h^1)^{-1}\nabla=\nabla(T_h^0)^{-1}$, and $T_h^0$ maps
$H^1_0(\Omega)$ onto $H^1_0(\widetilde\Omega_h)$. Hence
\[
 \pi_h^1\nabla q
 =(T_h^1)^{-1}\widetilde\pi_h^1\nabla T_h^0q
 =(T_h^1)^{-1}\nabla\widetilde\pi_h^0T_h^0q
 =\nabla\pi_h^0q.
\]

Now let $v\in W^{1,p}(\Omega;\mathbb C^3)$ with $t(v)=0$.
The boundary moments of $I_hv$ depend only on $t(v)$, so
$I_hv\in V_h^0$ and $\pi_h^1I_hv=I_hv$. By
\eqref{eq:commuting-projections} and \eqref{eq:edge-interpolation-field},
\[
 \|v-\pi_h^1v\|_{L^p}
 =\|(I-\pi_h^1)(v-I_hv)\|_{L^p}
 \le C\|v-I_hv\|_{L^p}
 \le Ch\|v\|_{W^{1,p}}.
\]

The case $r=2$ is used only in Lemma~\ref{lem:discrete-compactness}.
Let $v\in H^1(\Omega;\mathbb C^3)$ with $t(v)=0$, and set
$\widetilde v:=T_h^1v$. Then
$\widetilde v\in H_0(\mathrm{curl};\widetilde\Omega_h)$,
$\widetilde v|_{\widetilde K}\in H^1(\widetilde K)$ for every
$\widetilde K$, and
\[
 \Big(\sum_{\widetilde K}
       \|\widetilde v\|_{H^1(\widetilde K)}^2\Big)^{1/2}
 +\|\mathrm{curl}\,\widetilde v\|_{L^2(\widetilde\Omega_h)}
 \le C\|v\|_{H^1(\Omega)}.
\]
In particular, $\widetilde v$ satisfies homogeneous tangential
boundary conditions on $\Gamma=\partial\widetilde\Omega_h$ in the
integration-by-parts sense of \cite[Section~10]{GawlikHolstLicht}.
We apply the Scott-Zhang-type interpolant $\mathcal J$ of
\cite[Theorem~10.3]{GawlikHolstLicht}, the vector-calculus form of
\cite[Theorem~9.1 and Corollary~9.2]{GawlikHolstLicht}, on the straight
mesh, with $\mathcal U$ the boundary faces, the first-kind
N\'ed\'elec space of degree $r=k-1$ in the notation of
\cite{GawlikHolstLicht}, $m=1$ and $l=0$, separately to real and
imaginary parts. It gives
$\widetilde v_h:=\mathcal J\widetilde v\in\widetilde V_h^0$ with
\[
 \|\widetilde v-\widetilde v_h\|_{L^2(\widetilde K)}
 \le C\sum_{\widetilde K'\cap\widetilde K\neq\emptyset}
 h_{\widetilde K'}
 \bigl(\|\widetilde v\|_{H^1(\widetilde K')}
       +\|\mathrm{curl}\,\widetilde v\|_{L^2(\widetilde K')}\bigr),
\]
where $C$ depends only on $k$ and the shape regularity of
$\widetilde{\mathcal K}_h$; only elementwise $H^1$ regularity of
$\widetilde v$ enters. Squaring, summing over $\widetilde K$ and
using the bounded overlap of the patches gives
$\|\widetilde v-\widetilde v_h\|_{L^2(\widetilde\Omega_h)}
\le Ch\|v\|_{H^1(\Omega)}$. With
$v_h:=(T_h^1)^{-1}\widetilde v_h\in V_h^0$ and $\pi_h^1v_h=v_h$,
\[
 \|v-\pi_h^1v\|_{L^2}
 =\|(I-\pi_h^1)(v-v_h)\|_{L^2}
 \le C\|v-v_h\|_{L^2}
 \le Ch\|v\|_{H^1}.
\]
\end{proof}

We need the following estimate. Let $1<r<\infty$. On the smooth domain $\Omega$, if
$v,\curl v\in L^r(\Omega;\C^3)$, $\divv v\in L^r(\Omega;\C)$,
and $\tr(v)=0$, then $v\in W^{1,r}(\Omega;\C^3)$ and
\begin{equation}
 \norm v_{W^{1,r}}
 \le C\bigl(\norm{\curl v}_{L^r}+\norm{\divv v}_{L^r}
            +\norm v_{L^r}\bigr);
 \label{eq:vector-regularity}
\end{equation}
see \cite[Lemma~3.8(2), Eq.~(3.63)]{KozonoYanagisawa}.

The next lemma verifies discrete compactness on  curvilinear elements.
\begin{lemma}
\label{lem:discrete-compactness}
Suppose $w_h\in V_h^0$ and
\begin{equation}
 (w_h,\nabla q_h)=0\qquad \forall\:q_h\in S_h^0.
 \label{eq:discrete-gradient-orthogonality}
\end{equation}
Set $w:=w_h-Pw_h$. For $h\le1$ sufficiently small,
\begin{equation}
 \norm w_{H^1}\le C\norm{w_h}_{H(\curl)},\qquad
 \norm{w_h-w}_{L^2}\le Ch\norm{w_h}_{H(\curl)},\qquad
 \norm{w_h}_{L^p}\le C\norm{w_h}_{H(\curl)}.
 \label{eq:discrete-lift-estimates}
\end{equation}
In particular, if $h_n\to0$ and $w_{h_n}\in V_{h_n}^0$ satisfy
\eqref{eq:discrete-gradient-orthogonality} and are bounded in
$H(\curl;\Omega)$, then a subsequence converges strongly in $L^2(\Omega)$.
\end{lemma}
\begin{proof}
We use the standard argument for discrete compactness; see
\cite[Lemma~4.5 and Theorem~4.9]{Hiptmair2002}. We record the estimates
for our mapped spaces, since the quantitative $L^2$ bound will also
give the $L^p$ estimate.

By \eqref{eq:unweighted-projections}, $w=(I-P)w_h$ satisfies
\[
 \divv w=0,\qquad \tr(w)=0,\qquad
 \curl w=\curl w_h,\qquad
 \norm w_{L^2}\le\norm{w_h}_{L^2}.
\]
Thus \eqref{eq:vector-regularity}, with $r=2$, gives
$\norm w_{H^1}\le C\norm{w_h}_{H(\curl)}$.
Write $Pw_h=\nabla\varphi$ with $\varphi\in H_0^1(\Omega)$.
The projection and commuting properties in
\eqref{eq:commuting-projections} imply
\[
 d_h:=w_h-\pi_h^1w
     =\pi_h^1\nabla\varphi
     =\nabla\pi_h^0\varphi\in\nabla S_h^0.
\]
Both $w_h$ and $w$ are $L^2$-orthogonal to $d_h$, by
\eqref{eq:discrete-gradient-orthogonality} and
\eqref{eq:unweighted-projections}. Consequently,
\[
 \norm{d_h}_{L^2}^2=(w-\pi_h^1w,d_h),\qquad
 \norm{d_h}_{L^2}\le\norm{w-\pi_h^1w}_{L^2}
                  \le Ch\norm w_{H^1},
\]
where the last inequality is \eqref{eq:projection-approximation}.
Since $w_h-w=d_h+(\pi_h^1w-w)$, this proves the $L^2$ estimate
in \eqref{eq:discrete-lift-estimates}.

For the $L^p$ estimate, use the $L^p$ boundedness of $\pi_h^1$,
$H^1(\Omega)\hookrightarrow L^p(\Omega)$, and
\eqref{eq:inverse-estimate} with $(r,s)=(2,p)$:
\begin{align*}
 \norm{w_h}_{L^p}
 \le\norm{\pi_h^1w}_{L^p}+\norm{d_h}_{L^p}\le C\norm w_{H^1}
        +Ch^{-3(1/2-1/p)}\norm{d_h}_{L^2}&\le C(1+h^{3/p-1/2})\norm w_{H^1}\\
 &\le C\norm{w_h}_{H(\curl)}.
\end{align*}
Here $p\le6$ makes the exponent $3/p-1/2$ nonnegative.
Finally, for a sequence as in the statement, the fields
$w^{(n)}:=(I-P)w_{h_n}$ are bounded in $H^1$.
After passing to a subsequence,
$w^{(n)}\to w$ in $L^2$ by
the compact embedding $H^1(\Omega)\compactembed L^2(\Omega)$.
The $L^2$ estimate in \eqref{eq:discrete-lift-estimates} then gives
$w_{h_n}\to w$ in $L^2$ as well.
\end{proof}

For $F\in L^2(\Omega;\C^3)$ and
$g_h\in\tr(V_h):=\{\tr(v_h):v_h\in V_h\}$, the linear finite element
problem is to find $u_h\in V_h$ such that
\begin{equation}
 \tr(u_h)=g_h,\qquad
 a_j(u_h,v_h)=(F,v_h)\quad\forall\:v_h\in V_h^0,\qquad j\in\{1,2\}.
 \label{eq:discrete-linear}
\end{equation}
Our next result proves uniform discrete stability.
\begin{proposition}
\label{prop:linear-stability}
For the fixed nonresonant frequencies $\omega,2\omega$, there are constants $h_0,C>0$, independent of $h$, such that for $h\le h_0$
and $j=1,2$,
\begin{equation}
 \norm{u_h}_{H(\curl)}\le C
 \sup_{0\ne v_h\in V_h^0}
       \frac{|a_j(u_h,v_h)|}{\norm{v_h}_{H(\curl)}}
 \qquad \forall\:u_h\in V_h^0.
 \label{eq:discrete-infsup}
\end{equation}
Consequently, \eqref{eq:discrete-linear} has a unique solution for every
$F\in L^2(\Omega;\C^3)$ and $g_h\in\tr(V_h)$. If $g_h=0$, then
\begin{equation}
 \norm{u_h}_{H(\curl)}\le C\norm F_{L^2}.
 \label{eq:discrete-energy-estimate}
\end{equation}
If $u$ solves \eqref{eq:continuous-linear} and $u_h$ solves
\eqref{eq:discrete-linear} with the same $F$, then
\begin{equation}
 \norm{u-u_h}_{H(\curl)}\le C
 \inf_{\substack{v_h\in V_h\\\tr(v_h)=g_h}}
              \norm{u-v_h}_{H(\curl)}.
 \label{eq:linear-quasioptimality}
\end{equation}
\end{proposition}
\begin{proof}
This is the usual asymptotic stability result for the Maxwell source
problem; see \cite[Theorem~5.7]{Hiptmair2002} for affine-equivalent
spaces and real material coefficients. We give the compactness argument
for our mapped spaces and keep the scalar decomposition explicit
because $\varepsilon$ may be complex.

Fix $j$. If \eqref{eq:discrete-infsup} fails on arbitrarily fine meshes,
there are a sequence of meshes with mesh size $h_n\to0$ and $u_n\in V_{h_n}^0$ such that
\begin{equation}
 \norm{u_n}_{H(\curl)}=1,\qquad
 \eta_n:=\sup_{0\ne v_n\in V_{h_n}^0}
 \frac{|a_j(u_n,v_n)|}{\norm{v_n}_{H(\curl)}}\longrightarrow0.
 \label{eq:linear-normalization}
\end{equation}
Since $\operatorname{Re}\varepsilon\ge\varepsilon_0$, there is a unique
$\varphi_n\in S_{h_n}^0$ satisfying
\begin{equation}
 (\varepsilon\nabla\varphi_n,\nabla q_n)
 =(\varepsilon u_n,\nabla q_n)
 \qquad \forall\,q_n\in S_{h_n}^0.
 \label{eq:linear-weighted-decomposition}
\end{equation}
Testing \eqref{eq:linear-normalization} with $\nabla\varphi_n$ and
using \eqref{eq:sesquilinear-form} yields
\[
 (j\omega)^2\varepsilon_0\norm{\nabla\varphi_n}_{L^2}^2
 \le |a_j(u_n,\nabla\varphi_n)|
 \le\eta_n\norm{\nabla\varphi_n}_{L^2},
 \mbox{ so } \norm{\nabla\varphi_n}_{L^2}\longrightarrow0.
\]
Set $z_n:=u_n-\nabla\varphi_n$ and decompose
\[
 z_n=w_n+\nabla\psi_n,\qquad
 \nabla\psi_n:=P_{h_n}z_n,\qquad
 w_n:=(I-P_{h_n})z_n.
\]
Then $w_n$ satisfies \eqref{eq:discrete-gradient-orthogonality} and
$\norm{w_n}_{H(\curl)}\le\norm{z_n}_{H(\curl)}\le C$.
Lemma~\ref{lem:discrete-compactness} gives a subsequence, not relabeled,
with $w_n\to w$ in $L^2$.
The weighted orthogonality in \eqref{eq:linear-weighted-decomposition}
gives
\begin{equation}
 (\varepsilon\nabla\psi_n,\nabla q_n)
 =-(\varepsilon w_n,\nabla q_n)
 \qquad \forall\,q_n\in S_{h_n}^0.
 \label{eq:linear-scalar-discrete}
\end{equation}
Let $\psi\in H_0^1(\Omega)$ solve
\begin{equation}
 (\varepsilon\nabla\psi,\nabla q)
 =-(\varepsilon w,\nabla q)
 \qquad \forall\,q\in H_0^1(\Omega).
 \label{eq:linear-scalar-continuous}
\end{equation}
The usual coercivity estimate for
\eqref{eq:linear-scalar-discrete}-\eqref{eq:linear-scalar-continuous}
gives
\begin{equation}
 \norm{\nabla\psi_n-\nabla\psi}_{L^2}
 \le C\left(\norm{w_n-w}_{L^2}
       +\inf_{q_n\in S_{h_n}^0}
                    \norm{\nabla\psi-\nabla q_n}_{L^2}\right)
 \longrightarrow0.
 \label{eq:linear-scalar-convergence}
\end{equation}
The approximation term tends to zero by the density of
$C_c^\infty(\Omega)$ in $H_0^1(\Omega)$ and the convergence of the mapped
scalar interpolants in $H^1$ for each fixed smooth function.
It follows that $u_n\to u:=w+\nabla\psi$ in $L^2$.
After passing to a further subsequence,
\begin{equation}
 u_n\rightharpoonup u\quad\text{in }H(\curl;\Omega),\qquad
 \curl u_n\rightharpoonup\curl u
                    \quad\text{in }L^2(\Omega;\C^3).
 \label{eq:linear-weak-convergence}
\end{equation}
As a closed linear subspace, $H_0(\curl;\Omega)$ is weakly closed in $H(\curl;\Omega)$, so $u\in H_0(\curl;\Omega)$.

For $v\in H_0(\curl;\Omega)$, choose smooth compactly supported
$v^{(m)}\to v$ in $H(\curl)$. Since $I_{h_n}v^{(m)}\to v^{(m)}$
by \eqref{eq:edge-interpolation} for each fixed $m$, a diagonal choice
gives $v_n\in V_{h_n}^0$ with $v_n\to v$ in $H(\curl)$.
Thus, \eqref{eq:linear-normalization} and
\eqref{eq:linear-weak-convergence} imply
\[
 a_j(u,v)=\lim_{n\to\infty}a_j(u_n,v_n)=0.
\]
For $H:=(ij\omega)^{-1}\mu^{-1}\curl u$, this identity gives
$\curl H=-ij\omega\varepsilon u\in L^2$.
Hence $(u,H)$ satisfies \eqref{eq:nonresonance}, and $u=H=0$.
By \eqref{eq:sesquilinear-form} and \eqref{eq:linear-normalization},
\[
 \frac{\mu_0}{\norm\mu_{L^\infty}^2}\norm{\curl u_n}_{L^2}^2
 \le \operatorname{Re}(\mu^{-1}\curl u_n,\curl u_n)
 \le \eta_n
       +(j\omega)^2\norm\varepsilon_{L^\infty}\norm{u_n}_{L^2}^2
 \longrightarrow0.
\]
Together with $u_n\to0$ in $L^2$, this contradicts the normalization
in \eqref{eq:linear-normalization} and proves
\eqref{eq:discrete-infsup}.

Subtracting a discrete lift of $g_h$ reduces
\eqref{eq:discrete-linear} to a square linear system on $V_h^0$.
Its matrix is injective by \eqref{eq:discrete-infsup}, hence invertible.
For $g_h=0$, the same estimate and
$|(F,v_h)|\le\norm F_{L^2}\norm{v_h}_{H(\curl)}$ give
\eqref{eq:discrete-energy-estimate}.

Finally, subtracting \eqref{eq:discrete-linear} from
\eqref{eq:continuous-linear} gives
$a_j(u-u_h,w_h)=0$ for every $w_h\in V_h^0$.
For $v_h\in V_h$ with $\tr(v_h)=g_h$,
\eqref{eq:discrete-infsup} and \eqref{eq:form-boundedness} yield
\[
 \norm{u_h-v_h}_{H(\curl)}
 \le C\sup_{0\ne w_h\in V_h^0}
       \frac{|a_j(u-v_h,w_h)|}{\norm{w_h}_{H(\curl)}}
 \le C\norm{u-v_h}_{H(\curl)}.
\]
The triangle inequality and the infimum over all such $v_h$ prove
\eqref{eq:linear-quasioptimality}.
\end{proof}

\section{\texorpdfstring{$L^p$}{Lp} estimates and linear approximation}\label{sec:lp-bridge}
Remark~\ref{rem:counterexample} shows why the energy estimate
\eqref{eq:discrete-energy-estimate} alone cannot control the nonlinear quadratic
terms in SHG uniformly in $h$. We therefore seek $L^p$ estimates for solutions
of the discrete linear Maxwell problem. The main additional step is a scalar estimate with coefficient
$\varepsilon$, which allows us to separate the discrete gradient
component from the rest of the field.  We first estimate the interpolation error of an edge field and a Lipschitz coefficient.

\begin{lemma}
\label{lem:multiplier}
Let $\varepsilon\in W^{1,\infty}(\Omega;\C)$. For
$x_h\in V_h^0$, the elementwise canonical interpolant satisfies
\begin{equation}
 I_h(\varepsilon x_h)\in V_h^0,\qquad
 \norm{\varepsilon x_h-I_h(\varepsilon x_h)}_{L^p}
      \le Ch\norm{\nabla\varepsilon}_{L^\infty}\norm{x_h}_{L^p}.
 \label{eq:multiplier}
\end{equation}
\end{lemma}
\begin{proof}
On the reference element, $\widehat\varepsilon\,\widehat x_h$ is
Lipschitz continuous, so its edge moments are defined. Multiplication by the
continuous representative of $\varepsilon$ preserves the matching
tangential components and the zero boundary trace.

We compare $\varepsilon$ with a constant on each element. Fix
$\check K=\check F_K(\widehat K)$ and write
\[
 \widehat x_h:=D\check F_K^T(x_h\circ\check F_K),
 \qquad \widehat\varepsilon:=\varepsilon\circ\check F_K,\qquad r_K:=\widehat{\varepsilon}-c_K,
\]
where $c_K:=\widehat\varepsilon(\widehat x_0)$ at a fixed point
$\widehat x_0\in\widehat K$. Since $\widehat x_h$ belongs to the
reference edge space, $\widehat I(c_K\widehat x_h)=c_K\widehat x_h$,
and hence
\[
 \widehat\varepsilon \widehat x_h-\widehat I(\widehat\varepsilon\widehat x_h)
 =r_K \widehat x_h-\widehat{I}(r_K\widehat{x}_h).
\]
The chain rule and the bound \(\|D\check F_K\|_{L^\infty}\le Ch\) give
\[
\|\widehat\nabla r_K\|_{L^\infty}
\le Ch\|\nabla\varepsilon\|_{L^\infty(\check K)}.
\]
Since \(r_K(\widehat x_0)=0\), integrating along segments in the reference tetrahedron also gives
\[
\|r_K\|_{L^\infty}
\le Ch\|\nabla\varepsilon\|_{L^\infty(\check K)}.
\]
Now use the product rule:
\[
\begin{aligned}
\|r_K\widehat x_h\|_{W^{1,p}}
&\le C\left(
 \|r_K\|_{L^\infty}\|\widehat x_h\|_{W^{1,p}}
 +\|\widehat\nabla r_K\|_{L^\infty}\|\widehat x_h\|_{L^p}
 \right)\\
&\le Ch\|\nabla\varepsilon\|_{L^\infty(\check K)}
            \|\widehat x_h\|_{L^p}.
\end{aligned}
\]
The second line uses the reference-element inverse estimate
\[
\|\widehat x_h\|_{W^{1,p}(\widehat K)}
\le C\|\widehat x_h\|_{L^p(\widehat K)}.
\]
There is no power of \(h\) here because the reference element is fixed. However, the constant can depend on the degree of the fixed polynomial. The boundedness of \(\widehat I:W^{1,p}\to L^p\) then proves
\[
\|\widehat\varepsilon\widehat x_h
-\widehat I(\widehat\varepsilon\widehat x_h)\|_{L^p}
\le Ch\|\nabla\varepsilon\|_{L^\infty(\check K)}
           \|\widehat x_h\|_{L^p}.
\]
Scaling back gives the stated local estimate and summing gives the global one. 
\end{proof}

Estimate \eqref{eq:gradient-projections} concerns the unweighted
projection $P_h$. The next result gives the corresponding $L^p$
control for the scalar problem with coefficient $\varepsilon$.
Only its $L^2$ coercivity was needed in the proof of
Proposition~\ref{prop:linear-stability}.

\begin{proposition}
\label{thm:weighted-gradient}
For $F\in L^p(\Omega;\C^3)$ and
sufficiently small $h$, the unique solution $\varphi_h\in S_h^0$ of
\begin{equation}
 (\varepsilon\nabla\varphi_h,\nabla q_h)=(F,\nabla q_h)
       \qquad \forall\:q_h\in S_h^0
 \label{eq:scalar-flux}
\end{equation}
satisfies
\begin{equation}
 \norm{\nabla\varphi_h}_{L^p}\le C\norm F_{L^p},
 \label{eq:weighted-gradient-stability}
\end{equation}
with $C$ independent of $h$.
\end{proposition}
\begin{proof}
Since $\operatorname{Re}\varepsilon\ge\varepsilon_0$, the scalar form
in \eqref{eq:scalar-flux} is coercive, giving unique solvability.
To obtain \eqref{eq:weighted-gradient-stability}, we prove that,
for sufficiently small $h$,
\begin{equation}
 \norm{x_h}_{L^p}\le C\norm{P_h(\varepsilon x_h)}_{L^p}
 \qquad \forall\,x_h\in\nabla S_h^0.
 \label{eq:weighted-gradient-inverse}
\end{equation}
The corresponding $L^2$ estimate follows directly from coercivity.
Indeed, since $P_hx_h=x_h$,
\begin{equation}
 \varepsilon_0\norm{x_h}_{L^2}^2
 \le\operatorname{Re}(\varepsilon x_h,x_h)
 =\operatorname{Re}(P_h(\varepsilon x_h),x_h)
 \le\norm{P_h(\varepsilon x_h)}_{L^2}\norm{x_h}_{L^2}.
 \label{eq:weighted-gradient-coercivity}
\end{equation}

Suppose now that \eqref{eq:weighted-gradient-inverse} fails on
arbitrarily fine meshes. We can then choose a sequence $h\to0$ with \(\norm{x_h}_{L^p}=1\) and  \(\norm{P_h(\varepsilon x_h)}_{L^p}\to0\).
By \eqref{eq:weighted-gradient-coercivity} and
$L^p(\Omega)\hookrightarrow L^2(\Omega)$, we have
$x_h\to0$ in $L^2$.
To reach a contradiction, we show that this sequence is relatively
compact in $L^p$. Set $v_h:=\varepsilon x_h$, $w_h:=(I-P)v_h$, and
$y_h:=(I-P_h)v_h$. The continuous component $w_h$ satisfies
\[
 \divv w_h=0,\qquad
 \curl w_h=\nabla\varepsilon\times x_h,\qquad
 \tr(w_h)=0.
\]
Thus \eqref{eq:gradient-projections} and
\eqref{eq:vector-regularity} give
\[
 \norm{w_h}_{W^{1,p}}
 \le C\bigl(\norm{w_h}_{L^p}
              +\norm{\nabla\varepsilon\times x_h}_{L^p}\bigr)
 \le C.
\]
To compare $y_h$ with $w_h$, we use the two gradient projections. By \eqref{eq:unweighted-projections},
$w_h=(I-P)v_h$ is orthogonal to $\nabla H_0^1(\Omega)$, so $P_hw_h=0$.
Moreover, $v_h-w_h=Pv_h=\nabla\varphi$ for some $\varphi\in H_0^1(\Omega)$.
The gradient identity in \eqref{eq:commuting-projections} gives
$\pi_h^1(v_h-w_h)=\nabla\pi_h^0\varphi\in\nabla S_h^0$.
Since $I-P_h$ annihilates this gradient,
\begin{align*}
 y_h-w_h
 &=(I-P_h)(v_h-w_h)\\
 &=(I-P_h)\bigl((v_h-w_h)-\pi_h^1(v_h-w_h)\bigr)\\
 &=(I-P_h)(v_h-\pi_h^1v_h)+(I-P_h)(\pi_h^1w_h-w_h).
\end{align*}
Using \eqref{eq:gradient-projections}, \eqref{eq:commuting-projections},
and
$\pi_h^1I_hv_h=I_hv_h$, we obtain
\begin{align*}
 \norm{y_h-w_h}_{L^p}
 &\le C\bigl(\norm{v_h-I_hv_h}_{L^p}
             +\norm{w_h-\pi_h^1w_h}_{L^p}\bigr)\le Ch\bigl(\norm{x_h}_{L^p}+\norm{w_h}_{W^{1,p}}\bigr)
 \le Ch,
\end{align*}
where the second inequality follows from
Lemmas~\ref{lem:multiplier} and \ref{lem:commuting}. The compact embedding
$W^{1,p}(\Omega)\compactembed L^p(\Omega)$ therefore makes
$y_h$ relatively compact in $L^p$. Since
\[
 x_h=\varepsilon^{-1}(P_hv_h+y_h),
 \qquad P_hv_h\to0\quad\text{in }L^p,
\]
the same holds for $x_h$.
After passing to a subsequence, $x_h\to x$ in $L^p$.
But $x_h\to0$ in $L^2$, so $x=0$, contradicting
$\norm{x_h}_{L^p}=1$. This proves
\eqref{eq:weighted-gradient-inverse}. 

Finally, \eqref{eq:scalar-flux} gives
$P_h(\varepsilon\nabla\varphi_h)=P_hF$.
Applying \eqref{eq:weighted-gradient-inverse} and
\eqref{eq:gradient-projections}, we conclude that
\[
 \norm{\nabla\varphi_h}_{L^p}
 \le C\norm{P_h(\varepsilon\nabla\varphi_h)}_{L^p}
 =C\norm{P_hF}_{L^p}
 \le C\norm F_{L^p}.
\]
\end{proof}

Our next result concerns stability of a weighted discrete divergence free function. 
\begin{lemma}
\label{lem:weighted-orthogonality}
If $z_h\in V_h^0$ satisfies 
\begin{equation}
 (\varepsilon z_h,\nabla q_h)=0\qquad \forall\:q_h\in S_h^0,
 \label{eq:weighted-orthogonality}
\end{equation}
then, for sufficiently small $h$,
\begin{equation}
    \norm{z_h}_{L^p}\le C\norm{z_h}_{H(\curl)}.
\end{equation}
\end{lemma}
\begin{proof}
Use the unweighted projection to write
$z_h=w_h+\nabla\psi_h$, where
$\nabla\psi_h:=P_hz_h$ and $\psi_h\in S_h^0$.
Then $w_h$ satisfies \eqref{eq:discrete-gradient-orthogonality}, and \(\norm{w_h}_{L^2}\le\norm{z_h}_{L^2}\) with \(\curl w_h=\curl z_h\).
Estimate \eqref{eq:discrete-lift-estimates}
therefore gives
\[
 \norm{w_h}_{L^p}
 \le C\norm{w_h}_{H(\curl)}
 \le C\norm{z_h}_{H(\curl)}.
\]
To estimate the gradient component, substitute this decomposition
into \eqref{eq:weighted-orthogonality}:
\[
 (\varepsilon\nabla\psi_h,\nabla q_h)
 =-(\varepsilon w_h,\nabla q_h)
 \qquad \forall\,q_h\in S_h^0.
\]
Applying \eqref{eq:weighted-gradient-stability} with
$F:=-\varepsilon w_h$ yields
\[
 \norm{\nabla\psi_h}_{L^p}
 \le C\norm{\varepsilon w_h}_{L^p}
 \le C\norm{w_h}_{L^p}.
\]
Combining the estimates for the two components, we conclude that
\[
 \norm{z_h}_{L^p}
 \le\norm{w_h}_{L^p}+\norm{\nabla\psi_h}_{L^p}
 \le C\norm{z_h}_{H(\curl)}.
\]
\end{proof}

The first main result of this section proves uniform discrete $L^p$ stability of the finite element solution:
\begin{theorem}
\label{thm:discrete-Lp}
If $F\in L^p(\Omega;\C^3)$, the solution of
\eqref{eq:discrete-linear} with $g_h=0$ satisfies, for sufficiently small $h$,
\begin{equation}
 \norm{u_h}_{H(\curl)}+\norm{u_h}_{L^p}\le C\norm F_{L^p},
 \qquad j=1,2,
 \label{eq:discrete-Lp}
\end{equation}
with $C$ independent of $h$.
\end{theorem}
\begin{proof}
We split $u_h$ into a discrete gradient and a field satisfying
the weighted orthogonality condition. Let $\varphi_h\in S_h^0$ solve
\[
 (\varepsilon\nabla\varphi_h,\nabla q_h)
 =(\varepsilon u_h,\nabla q_h)
 \qquad \forall\,q_h\in S_h^0,
\]
and set $z_h:=u_h-\nabla\varphi_h$. Then $z_h\in V_h^0$ satisfies
\eqref{eq:weighted-orthogonality}.
We first estimate the gradient component.
Testing \eqref{eq:discrete-linear} with $v_h=\nabla q_h$ gives
\[
 -(j\omega)^2(\varepsilon\nabla\varphi_h,\nabla q_h)
 =(F,\nabla q_h)
 \qquad \forall\,q_h\in S_h^0.
\]
The scalar gradient estimate \eqref{eq:weighted-gradient-stability}
therefore yields
\[
 \norm{\nabla\varphi_h}_{L^p}\le C\norm F_{L^p}.
\]
To control $z_h$, we use the energy estimate
\eqref{eq:discrete-energy-estimate}. Since
$\curl\nabla\varphi_h=0$ and $L^p(\Omega)\hookrightarrow L^2(\Omega)$,
\begin{align*}
 \norm{z_h}_{H(\curl)}
 &\le \norm{u_h}_{H(\curl)}+\norm{\nabla\varphi_h}_{L^2}\le C\norm F_{L^2}+C\norm{\nabla\varphi_h}_{L^p}
 \le C\norm F_{L^p}.
\end{align*}
Lemma~\ref{lem:weighted-orthogonality} now converts this into
an $L^p$ bound. Thus
\[
 \norm{u_h}_{L^p}
 \le \norm{z_h}_{L^p}+\norm{\nabla\varphi_h}_{L^p}
 \le C\norm{z_h}_{H(\curl)}+\norm{\nabla\varphi_h}_{L^p}
 \le C\norm F_{L^p}.
\]
Together with \eqref{eq:discrete-energy-estimate}, this proves
\eqref{eq:discrete-Lp}.
\end{proof}

For a field $u$ with trace $f_j$, define its linear finite element
approximation $R_{j,h}u\in V_h$ by
\begin{equation}
 \tr(R_{j,h}u)=f_{j,h},\qquad
 a_j(R_{j,h}u-u,v_h)=0\quad \forall\:v_h\in V_h^0.
 \label{eq:Ritz-definition}
\end{equation}
For sufficiently small $h$, \eqref{eq:discrete-infsup} gives unique solvability, and the next theorem provides approximation estimates for the linear problem.

\begin{theorem}
\label{thm:Ritz}
If $u,\curl u\in W^{1,p}(\Omega;\C^3)$, $\tr(u)=f_j$, and $h$ is
sufficiently small, then
\begin{align}
 \norm{u-R_{j,h}u}_{H(\curl)}+\norm{u-R_{j,h}u}_{L^p}
 &\le Ch\bigl(\norm u_{W^{1,p}}+\norm{\curl u}_{W^{1,p}}\bigr),
 \label{eq:Ritz-error}\\
 \norm{u-R_{j,h}u}_{L^\infty}
 &\le Ch^{1-3/p}\bigl(\norm u_{W^{1,p}}+\norm{\curl u}_{W^{1,p}}\bigr).
 \label{eq:Ritz-max-error}
\end{align}
\end{theorem}
\begin{proof}
Set $M_p(u):=\norm u_{W^{1,p}}+\norm{\curl u}_{W^{1,p}}$.
Since $R_{j,h}u$ and $I_hu$ have the same tangential trace,
$R_{j,h}u-I_hu\in V_h^0$. By \eqref{eq:Ritz-definition},
\[
 a_j(R_{j,h}u-I_hu,v_h)=a_j(u-I_hu,v_h)
 \qquad \forall\,v_h\in V_h^0.
\]
The inf-sup estimate \eqref{eq:discrete-infsup},
boundedness \eqref{eq:form-boundedness}, and interpolation estimate
\eqref{eq:edge-interpolation} therefore give
\[
 \norm{R_{j,h}u-I_hu}_{H(\curl)}
 \le C\norm{u-I_hu}_{H(\curl)}
 \le ChM_p(u).
\]
The triangle inequality then yields
$\norm{u-R_{j,h}u}_{H(\curl)}\le ChM_p(u)$. 

To obtain the $L^p$ estimate, we subtract a discrete gradient from
$R_{j,h}u-I_hu$ so that the remaining field satisfies the
weighted orthogonality condition \eqref{eq:weighted-orthogonality}.
Choose $r_h\in S_h^0$ such that
\[
 (\varepsilon\nabla r_h,\nabla q_h)
 =(\varepsilon(u-I_hu),\nabla q_h)
 \qquad \forall\,q_h\in S_h^0.
\]
The scalar gradient estimate \eqref{eq:weighted-gradient-stability}
and \eqref{eq:edge-interpolation-field} give
\[
 \norm{\nabla r_h}_{L^p}
 \le C\norm{u-I_hu}_{L^p}
 \le Ch\norm u_{W^{1,p}}.
\]
Set $e_h:=R_{j,h}u-I_hu-\nabla r_h\in V_h^0$.
Using the equation for $r_h$ and testing
\eqref{eq:Ritz-definition} with $v_h=\nabla q_h$ gives
\[
 (\varepsilon e_h,\nabla q_h)
 =(\varepsilon(R_{j,h}u-u),\nabla q_h)=0
 \qquad \forall\,q_h\in S_h^0.
\]
Thus Lemma~\ref{lem:weighted-orthogonality} applies to $e_h$, yielding
\begin{align*}
 \norm{e_h}_{L^p}
 &\le C\norm{e_h}_{H(\curl)}\le C\bigl(\norm{R_{j,h}u-I_hu}_{H(\curl)}
                  +\norm{\nabla r_h}_{L^2}\bigr)
 \le ChM_p(u).
\end{align*}
Returning to the decomposition
$u-R_{j,h}u=(u-I_hu)-\nabla r_h-e_h$, we obtain
\[
 \norm{u-R_{j,h}u}_{L^p}
 \le \norm{u-I_hu}_{L^p}+\norm{\nabla r_h}_{L^p}
       +\norm{e_h}_{L^p}
 \le ChM_p(u).
\]
Together with the $H(\curl)$ bound, this proves \eqref{eq:Ritz-error}. 

For the $L^\infty$ estimate, we again split the error into
$u-I_hu$ and $I_hu-R_{j,h}u$.
Applying \eqref{eq:edge-interpolation-max} to the first term
and \eqref{eq:inverse-estimate} to the second gives
\begin{equation}
 \norm{u-R_{j,h}u}_{L^\infty}
 \le Ch^{1-3/p}\norm u_{W^{1,p}}
       +Ch^{-3/p}\norm{R_{j,h}u-I_hu}_{L^p}.
\label{eq:star}
\end{equation}
By \eqref{eq:Ritz-error} and \eqref{eq:edge-interpolation-field},
\[
 \norm{R_{j,h}u-I_hu}_{L^p}
 \le \norm{R_{j,h}u-u}_{L^p}+\norm{u-I_hu}_{L^p}
 \le ChM_p(u).
\]
Substituting this bound in (\ref{eq:star}) proves \eqref{eq:Ritz-max-error}.
\end{proof}

\section{Discrete solutions and error estimates}
\label{subsec:nonlinear-analysis}
Write $E:=(E_1,E_2)$ and $E_h:=(E_{1,h},E_{2,h})$. We first aim to show existence of finite element solutions generated by the fixed point (Picard) iteration. Let $E_h^0\in V_h^2$ solve
\begin{equation}
 \tr(E_{j,h}^0)=f_{j,h},\qquad a_j(E_{j,h}^0,v_h)=0\quad \forall\:v_h\in V_h^0,\qquad j=1,2.
 \label{eq:discrete-initial}
\end{equation}
For $n\ge0$, find $E_h^{n+1}\in V_h^2$ with
$\tr(E_{j,h}^{n+1})=f_{j,h}$, $j=1,2$, such that
\begin{align}
 a_1(E_{1,h}^{n+1},v_h)&=\omega^2
        (\chiTwo(\overline E_{1,h}^n\cdot E_{2,h}^n),v_h),
 \label{eq:discrete-iteration-first}\\
 a_2(E_{2,h}^{n+1},v_h)&=4\omega^2
        (\chiTwo(E_{1,h}^n\cdot E_{1,h}^n),v_h),
 \label{eq:discrete-iteration-second}
\end{align}
for all $v_h\in V_h^0$. Each step requires two linear solves.  

We will repeatedly use the following: for two bounded pairs
$V,W$, expanding the quadratic products gives, for $r=2,p$,
\begin{align}
 &\norm{\omega^2\chiTwo(\overline V_1\cdot V_2-
\overline W_1\cdot W_2)}_{L^r}
   +\norm{4\omega^2\chiTwo(V_1\cdot V_1-W_1\cdot W_1)}_{L^r}
 \notag\\[-2pt]
 &\hspace{15mm}\le C\norm{\chiTwo}_{L^\infty}
    \bigl(\norm V_{L^\infty}+\norm W_{L^\infty}\bigr)
    \norm{V-W}_{L^r}.
 \label{eq:quadratic-Lipschitz}
\end{align}
For example, to see the first estimate,
$\overline V_1\cdot V_2-\overline W_1\cdot W_2
 =\overline{V_1-W_1}\cdot V_2+\overline W_1\cdot(V_2-W_2)$.
 
For any $V\in (L^\infty(\Omega;\C^3))^2$, we write $\mathcal T_h(V)$ for the pair obtained by using
$V$ on the right-hand sides of
\eqref{eq:discrete-iteration-first}-\eqref{eq:discrete-iteration-second},
with traces $f_{1,h},f_{2,h}$. Therefore, $E_h^{n+1}=\mathcal T_h(E_h^n)$. 
Note  that, by combining \eqref{eq:quadratic-Lipschitz} with Theorem~\ref{thm:discrete-Lp} and \eqref{eq:discrete-energy-estimate}, we have, for $Y=L^p,H(\curl)$,
\begin{equation}
 \begin{aligned}
 \norm{\mathcal T_h(V)-\mathcal T_h(W)}_Y
 &\le C_L\norm{\chiTwo}_{L^\infty}
       \bigl(\norm V_{L^\infty}+\norm W_{L^\infty}\bigr)\norm{V-W}_Y.
 \end{aligned}
 \label{eq:Picard-map-Lipschitz}
\end{equation}
For $Y=H(\curl)$, we require $V-W\in (H(\curl;\Omega))^2$ and use \eqref{eq:quadratic-Lipschitz} with $r=2$.
Here $C_L$ is independent of $\chiTwo$ and combines the linear
stability constants with the quadratic product bound.
Only $\norm{\chiTwo}_{L^\infty}$ enters
\eqref{eq:Picard-map-Lipschitz}, since the sources are estimated in
$L^p$ or $L^2$. The continuous argument also differentiates the
sources, which accounts for $\norm{\chiTwo}_{W^{1,\infty}}$ in
\eqref{eq:continuous-polarization-product} and
\eqref{eq:continuous-data-smallness}.
No separate smallness assumption on $\chiTwo$ is needed, but larger
susceptibilities require smaller boundary data.

We now prove the existence of a discrete solution in the small-data case.
\begin{theorem}
\label{thm:discrete-existence}
There are constants $h_*,C_0>0$, independent of $\chiTwo$
and of the prescribed data, such that the following holds.
Let $C_L$ be the constant in \eqref{eq:Picard-map-Lipschitz} and set
$C_1:=2C_LC_0$. With $\delta_c$ as in
Theorem~\ref{thm:continuous-small-data}, define
\begin{equation}
 r_*:=\frac{1}{4C_L(1+\norm{\chiTwo}_{L^\infty})},
 \qquad
 \delta_*:=\min\left\{\delta_c,\frac{r_*}{C_0}\right\}.
 \label{eq:discrete-small-data-radii}
\end{equation} If $\norm f_{\partial,p}\le\delta_*$ and $0<h\le h_*$, the iterates
\eqref{eq:discrete-initial}-\eqref{eq:discrete-iteration-second}
converge in $(L^p(\Omega;\C^3))^2$ and $(H(\curl;\Omega))^2$ to a solution $E_h\in V_h^2$
of \eqref{eq:discrete-first}-\eqref{eq:discrete-second}, with
$\tr(E_{j,h})=f_{j,h}$, $j=1,2$. Moreover,
\begin{equation}
 \sup_{n\ge0}\norm{E_h^n}_{L^\infty}\le C_0\norm f_{\partial,p},
 \qquad
 \norm{E_h}_{L^\infty}\le C_0\norm f_{\partial,p}.
 \label{eq:discrete-max-bound}
\end{equation}
The pair $E_h$ is unique among solutions $U_h\in V_h^2$ satisfying
$\tr(U_{j,h})=f_{j,h}$, $j=1,2$, and $\norm{U_h}_{L^\infty}\le r_*$.
With $q:=C_1\norm{\chiTwo}_{L^\infty}\norm f_{\partial,p}$,
we have $q\le1/2$ and
\begin{equation}
 \norm{E_h-E_h^n}_Y
 \le\frac{q^n}{1-q}\norm{E_h^1-E_h^0}_Y,
 \qquad n\ge0,\quad Y=L^p,H(\curl).
 \label{eq:iteration-contraction}
\end{equation}
\end{theorem}

\begin{proof}
Fix $h_{\rm lin}>0$ such that
Proposition~\ref{prop:linear-stability},
Theorem~\ref{thm:discrete-Lp}, and Theorem~\ref{thm:Ritz}
hold for $0<h\le h_{\rm lin}$.
Since $\delta_*\le\delta_c$,
\eqref{eq:uniform-continuous-regularity} and the embedding
$W^{1,p}(\Omega)\hookrightarrow L^\infty(\Omega)$ give a constant
$A>0$, independent of $\chiTwo$ and the data, such that
\begin{equation}
 \sup_{n\ge0}\norm{E^n}_{L^\infty}\le A\norm f_{\partial,p},
 \qquad
 \norm E_{L^\infty}\le A\norm f_{\partial,p}.
 \label{eq:continuous-max-bound}
\end{equation}
Take $C_0:=2A$, so that $C_1=4C_LA$.
For $\norm f_{\partial,p}\le\delta_*$,
\eqref{eq:discrete-small-data-radii} gives
\[
 C_0\norm f_{\partial,p}\le r_*,
 \qquad
 q\le 2C_L\norm{\chiTwo}_{L^\infty}r_*\le\tfrac12.
\]
We compare the discrete iterates with the Ritz projections
$R_hE^n:=(R_{1,h}E_1^n,R_{2,h}E_2^n)$ to prove the $L^\infty$ bound.
The Ritz estimates \eqref{eq:Ritz-error}-\eqref{eq:Ritz-max-error}
and \eqref{eq:uniform-continuous-regularity} give, uniformly in $n$,
\begin{equation}
 \norm{E^n-R_hE^n}_{L^p}\le Ch\norm f_{\partial,p},
 \qquad
 \norm{E^n-R_hE^n}_{L^\infty}
 \le Ch^{1-3/p}\norm f_{\partial,p}.
 \label{eq:continuous-iterate-Ritz-errors}
\end{equation}
Write $\delta_n:=\norm{E_h^n-R_hE^n}_{L^p}$.
The initial equations \eqref{eq:continuous-initial} and
\eqref{eq:discrete-initial}, together with \eqref{eq:Ritz-definition},
give $E_h^0=R_hE^0$, so $\delta_0=0$.
Likewise, the continuous iteration equations
\eqref{eq:continuous-picard-first}-\eqref{eq:continuous-picard-second}
and \eqref{eq:Ritz-definition} give
\[
 R_hE^{n+1}=\mathcal T_h(E^n),
 \qquad E_h^{n+1}=\mathcal T_h(E_h^n).
\]

We now prove \eqref{eq:discrete-max-bound} by induction. Suppose the bound holds through step $n$.
Applying \eqref{eq:Picard-map-Lipschitz} to these identities gives,
for $0\le k\le n$,
\begin{align*}
 \delta_{k+1}
 \le C_L\norm{\chiTwo}_{L^\infty}
       \bigl(\norm{E_h^k}_{L^\infty}+\norm{E^k}_{L^\infty}\bigr)
       \norm{E_h^k-E^k}_{L^p}&\le q\bigl(\delta_k+\norm{R_hE^k-E^k}_{L^p}\bigr)
       \\
 &\le q\delta_k+Cqh\norm f_{\partial,p}.
\end{align*}
Here we used \eqref{eq:continuous-max-bound},
\eqref{eq:continuous-iterate-Ritz-errors}, and
$C_L(C_0+A)\le C_1$.
Since $\delta_0=0$ and $q\le1/2$, iteration gives
\begin{equation}
 \delta_{n+1}
 \le Ch\norm f_{\partial,p}\sum_{\ell=1}^{n+1}q^\ell
 \le Ch\norm f_{\partial,p}.
 \label{eq:Picard-comparison}
\end{equation}

The difference $E_h^{n+1}-R_hE^{n+1}$ is a discrete field, so
\eqref{eq:inverse-estimate} applies. Together with
\eqref{eq:continuous-max-bound}, \eqref{eq:continuous-iterate-Ritz-errors},
and \eqref{eq:Picard-comparison}, this gives
\begin{align*}
 \norm{E_h^{n+1}}_{L^\infty}
 &\le \norm{E^{n+1}}_{L^\infty}
       +\norm{E^{n+1}-R_hE^{n+1}}_{L^\infty}
       +Ch^{-3/p}\delta_{n+1}\le \bigl(A+C_Bh^{1-3/p}\bigr)\norm f_{\partial,p}.
\end{align*}
The same bound holds for $E_h^0$ because $\delta_0=0$.
Since $p>3$, choose $0<h_*\le\min\{h_{\rm lin},1\}$ so that
$C_Bh_*^{1-3/p}\le A$. As $C_0=2A$, this proves the initial bound
and closes the induction.
Both $A$ and $C_B$ are independent of $\chiTwo$ and
the data, so the same is true of $h_*$.

With \eqref{eq:discrete-max-bound} established for the iterates,
\eqref{eq:Picard-map-Lipschitz} applied to $E_h^n$ and $E_h^{n-1}$
gives
\begin{equation}
 \norm{E_h^{n+1}-E_h^n}_Y
 \le q\norm{E_h^n-E_h^{n-1}}_Y,
 \qquad n\ge1,\quad Y=L^p,H(\curl).
 \label{eq:increment-contraction}
\end{equation}
Summing these increments, we obtain, for $m>n\ge0$,
\[
 \norm{E_h^m-E_h^n}_Y
 \le\sum_{k=n}^{m-1}\norm{E_h^{k+1}-E_h^k}_Y
 \le\frac{q^n}{1-q}\norm{E_h^1-E_h^0}_Y.
\]
Thus $E_h^n\to E_h$ in $(L^p)^2$ and $(H(\curl))^2$, and letting
$m\to\infty$ gives \eqref{eq:iteration-contraction}.
For fixed $h$, finite dimensionality of $V_h^2$ also gives
$\norm{E_h^n-E_h}_{L^\infty}\to0$. Passing to the limit in
\eqref{eq:discrete-iteration-first}-\eqref{eq:discrete-iteration-second}
shows that $E_h$ satisfies \eqref{eq:discrete-first}-\eqref{eq:discrete-second},
the traces $\tr(E_{j,h})=f_{j,h}$, and \eqref{eq:discrete-max-bound}.

Finally, let $U_h,W_h$ be two discrete solutions with these traces
and $\norm{U_h}_{L^\infty},\norm{W_h}_{L^\infty}\le r_*$.
Since $U_h=\mathcal T_h(U_h)$ and $W_h=\mathcal T_h(W_h)$,
\eqref{eq:Picard-map-Lipschitz} and
\eqref{eq:discrete-small-data-radii} give

\[
 \norm{U_h-W_h}_{L^p}
 \le 2C_L\norm{\chiTwo}_{L^\infty}r_*\norm{U_h-W_h}_{L^p}
 \le \tfrac12\norm{U_h-W_h}_{L^p}.
\]
Hence $U_h=W_h$.
When $\chiTwo=0$, the iteration is stationary at the
initial linear solution. When the boundary data vanish, all iterates
vanish.
\end{proof}

We can now estimate the a priori error in the nonlinear discrete solution and
in the Picard iterates used to compute it. The first term in the total
error comes from the finite element approximation, while the second
decays as the iteration proceeds.
\begin{theorem}
\label{thm:error}
Under the hypotheses of Theorem~\ref{thm:discrete-existence},
\begin{equation}
 \norm{E-E_h}_{H(\curl)}
 \le C\sum_{j=1}^2
       \inf_{\substack{v_h\in V_h\\\tr(v_h)=f_{j,h}}}
        \norm{E_j-v_h}_{H(\curl)}.
 \label{eq:nonlinear-quasioptimality}
\end{equation}
Moreover,
\begin{align}
 \norm{E-E_h}_{H(\curl)}+\norm{E-E_h}_{L^p}
 &\le Ch\sum_{j=1}^2
       \bigl(\norm{E_j}_{W^{1,p}}+\norm{\curl E_j}_{W^{1,p}}\bigr)
 \le Ch\norm f_{\partial,p}
 \label{eq:nonlinear-error}
\end{align}
and
\begin{equation}
        \norm{E-E_h}_{L^\infty}
 \le Ch^{1-3/p}\sum_{j=1}^2
       \bigl(\norm{E_j}_{W^{1,p}}+\norm{\curl E_j}_{W^{1,p}}\bigr)
 \le Ch^{1-3/p}\norm f_{\partial,p}.
 \label{eq:nonlinear-max-error}
\end{equation}
For every $n\ge0$, the total iteration and approximation error satisfies
\begin{equation}
 \norm{E-E_h^n}_{H(\curl)}+\norm{E-E_h^n}_{L^p}
 \le C\bigl(h\norm f_{\partial,p}+q^n\norm{\chiTwo}_{L^\infty}\norm f_{\partial,p}^2\bigr).
 \label{eq:total-error}
\end{equation}
\end{theorem}
\begin{proof}
We first compare $E_h$ with $R_hE$. These fields have the same
discrete traces, so $E_h-R_hE\in(V_h^0)^2$.
Subtracting \eqref{eq:continuous-weak-first}-\eqref{eq:continuous-weak-second}
from \eqref{eq:discrete-first}-\eqref{eq:discrete-second}
and using \eqref{eq:Ritz-definition} gives, for $v_h\in V_h^0$,
\begin{align*}
 a_1(E_{1,h}-R_{1,h}E_1,v_h)
 &=\omega^2(\chiTwo(\overline E_{1,h}\cdot E_{2,h}
                  -\overline E_1\cdot E_2),v_h),\\
 a_2(E_{2,h}-R_{2,h}E_2,v_h)
 &=4\omega^2(\chiTwo(E_{1,h}\cdot E_{1,h}
                   -E_1\cdot E_1),v_h).
\end{align*}
Applying the linear stability estimates
\eqref{eq:discrete-Lp} and \eqref{eq:discrete-energy-estimate}
to these equations, followed by \eqref{eq:quadratic-Lipschitz},
yields, for $Y=L^p,H(\curl)$,
\[
 \norm{E_h-R_hE}_Y
 \le C_L\norm{\chiTwo}_{L^\infty}
       \bigl(\norm{E_h}_{L^\infty}+\norm E_{L^\infty}\bigr)
                  \norm{E_h-E}_Y
 \le q\norm{E_h-E}_Y.
\]
The last inequality follows from
\eqref{eq:continuous-max-bound} and \eqref{eq:discrete-max-bound}:
both fields have $L^\infty$ norm at most $C_0\norm f_{\partial,p}$,
and $2C_LC_0\norm{\chiTwo}_{L^\infty}\norm f_{\partial,p}=q$
by Theorem~\ref{thm:discrete-existence}.
The triangle inequality therefore gives
\[
 \norm{E-E_h}_Y
 \le \norm{E-R_hE}_Y+q\norm{E-E_h}_Y,
\]
and hence
\begin{equation}
 (1-q)\norm{E-E_h}_Y\le\norm{E-R_hE}_Y,
 \qquad Y=L^p,H(\curl).
 \label{eq:nonlinear-error-absorption}
\end{equation}
Since $q\le1/2$, it remains to estimate the linear approximation
error $E-R_hE$. The quasi-optimality estimate
\eqref{eq:linear-quasioptimality} gives
\eqref{eq:nonlinear-quasioptimality}, while
\eqref{eq:Ritz-error} and \eqref{eq:uniform-continuous-regularity}
give \eqref{eq:nonlinear-error}.

For the $L^\infty$ estimate, apply \eqref{eq:inverse-estimate}
to the discrete difference $R_hE-E_h$:
\begin{align*}
 \norm{E-E_h}_{L^\infty}
 &\le \norm{E-R_hE}_{L^\infty}
       +Ch^{-3/p}\norm{R_hE-E_h}_{L^p}\\
 &\le \norm{E-R_hE}_{L^\infty}
       +Ch^{-3/p}\norm{E-R_hE}_{L^p}.
\end{align*}
Here the second inequality follows from the triangle inequality
and \eqref{eq:nonlinear-error-absorption}.
The Ritz estimates \eqref{eq:Ritz-error}-\eqref{eq:Ritz-max-error},
together with \eqref{eq:uniform-continuous-regularity},
now prove \eqref{eq:nonlinear-max-error}. 

Finally, we estimate the first Picard increment.
Subtracting \eqref{eq:discrete-initial} from
\eqref{eq:discrete-iteration-first}-\eqref{eq:discrete-iteration-second}
at $n=0$ gives a linear discrete problem for
$E_h^1-E_h^0$ with zero tangential trace and quadratic sources
evaluated at $E_h^0$. Applying \eqref{eq:discrete-Lp}, followed by
\eqref{eq:quadratic-Lipschitz} with $V=E_h^0$ and $W=0$, yields
\begin{align*}
 \norm{E_h^1-E_h^0}_{H(\curl)}
 +\norm{E_h^1-E_h^0}_{L^p}
 \le C\norm{\chiTwo}_{L^\infty}
          \norm{E_h^0}_{L^\infty}\norm{E_h^0}_{L^p}&\le C\norm{\chiTwo}_{L^\infty}\norm{E_h^0}_{L^\infty}^2\\&
 \le C\norm{\chiTwo}_{L^\infty}\norm f_{\partial,p}^2,
\end{align*}
where we used the boundedness of $\Omega$ and
\eqref{eq:discrete-max-bound}.
Thus \eqref{eq:iteration-contraction} and $q\le1/2$ give
\[
 \norm{E_h-E_h^n}_Y
 \le \frac{q^n}{1-q}\norm{E_h^1-E_h^0}_Y
 \le Cq^n\norm{\chiTwo}_{L^\infty}\norm f_{\partial,p}^2,
 \qquad Y=L^p,H(\curl).
\]
Combining this with \eqref{eq:nonlinear-error} and the triangle
inequality gives
\[
 \norm{E-E_h^n}_Y
 \le \norm{E-E_h}_Y+\norm{E_h-E_h^n}_Y
 \le C\bigl(h\norm f_{\partial,p}
             +q^n\norm{\chiTwo}_{L^\infty}\norm f_{\partial,p}^2\bigr),
\]
which proves \eqref{eq:total-error}.
\end{proof}

For $n\ge1$, summing \eqref{eq:increment-contraction} gives
\begin{equation}
 \norm{E_h-E_h^n}_Y\le\frac{q}{1-q}\norm{E_h^n-E_h^{n-1}}_Y
                    \le\norm{E_h^n-E_h^{n-1}}_Y,
 \qquad Y=L^p,H(\curl),
 \label{eq:stopping}
\end{equation}
provided $q<1/2$ (unfortunately $q$ is not easy to estimate a priori).
Thus, for sufficiently small $q$, a computed increment below a chosen tolerance guarantees that the
remaining iteration error is below that tolerance. The error relative
to $E$ also includes the finite element error \eqref{eq:nonlinear-error}.

\begin{corollary}[Recovered magnetic fields]
Under the hypotheses of Theorem~\ref{thm:discrete-existence}, define
\begin{equation}
 H_{j,h}:=(ij\omega)^{-1}\mu^{-1}\curl E_{j,h},\qquad
 H_{j,h}^n:=(ij\omega)^{-1}\mu^{-1}\curl E_{j,h}^n,
 \qquad j=1,2.
 \label{eq:discrete-magnetic-recovery}
\end{equation}
Then $H_{j,h},H_{j,h}^n\in H(\divv;\Omega)$ and
\begin{equation}
 \divv(\mu H_{j,h})=0,\qquad
 \divv H_{j,h}=(ij\omega)^{-1}\nabla\mu^{-1}\cdot\curl E_{j,h},
 \label{eq:discrete-magnetic-divergence}
\end{equation}
with the same formulas for $H_{j,h}^n,E_{j,h}^n$. Furthermore,
\begin{align}
 \sum_{j=1}^2\norm{H_j-H_{j,h}}_{H(\divv)}&\le Ch\norm f_{\partial,p},
 \label{eq:magnetic-error}\\
 \sum_{j=1}^2\norm{H_j-H_{j,h}^n}_{H(\divv)}
       &\le C\bigl(h\norm f_{\partial,p}+q^n\norm{\chiTwo}_{L^\infty}\norm f_{\partial,p}^2\bigr)\qquad n\ge0.
 \label{eq:magnetic-total-error}
\end{align}
\end{corollary}
\begin{proof}
First, $\divv\curl E_{j,h}=0$ in distributions. Hence
\eqref{eq:discrete-magnetic-recovery} gives
\[
 \divv(\mu H_{j,h})=0,\qquad
 \divv H_{j,h}
 =(ij\omega)^{-1}\nabla\mu^{-1}\cdot\curl E_{j,h}.
\]
Since $\mu^{-1}\in W^{1,\infty}(\Omega)$,
$H_{j,h}\in H(\divv;\Omega)$, and the same calculation applies to
$H_{j,h}^n$. For the exact fields, \eqref{eq:magnetic-recovery}
similarly gives
\begin{equation}
 \divv(\mu H_j)=0,\qquad
 \divv H_j=(ij\omega)^{-1}\nabla\mu^{-1}\cdot\curl E_j.
 \label{eq:continuous-magnetic-divergence}
\end{equation}
The magnetic error is therefore controlled by the curl of the
electric error. Indeed, subtracting
\eqref{eq:discrete-magnetic-recovery} and
\eqref{eq:discrete-magnetic-divergence} from
\eqref{eq:magnetic-recovery} and
\eqref{eq:continuous-magnetic-divergence} gives
\[
 H_j-H_{j,h}
 =(ij\omega)^{-1}\mu^{-1}\curl(E_j-E_{j,h}),\quad \divv(H_j-H_{j,h})
 =(ij\omega)^{-1}\nabla\mu^{-1}\cdot\curl(E_j-E_{j,h}).
\]
Consequently,
\[
 \norm{H_j-H_{j,h}}_{H(\divv)}
 \le C\norm{\curl(E_j-E_{j,h})}_{L^2},\quad \norm{H_j-H_{j,h}^n}_{H(\divv)}
 \le C\norm{\curl(E_j-E_{j,h}^n)}_{L^2}.
\]
We conclude by summing over $j=1,2$ and applying
\eqref{eq:nonlinear-error} and \eqref{eq:total-error}.
\end{proof}

\section{Numerical experiments}\label{sec:num}
\begin{figure}[t]
  \centering
  \begin{subfigure}[t]{0.48\linewidth}
    \centering
    \includegraphics[width=\linewidth]{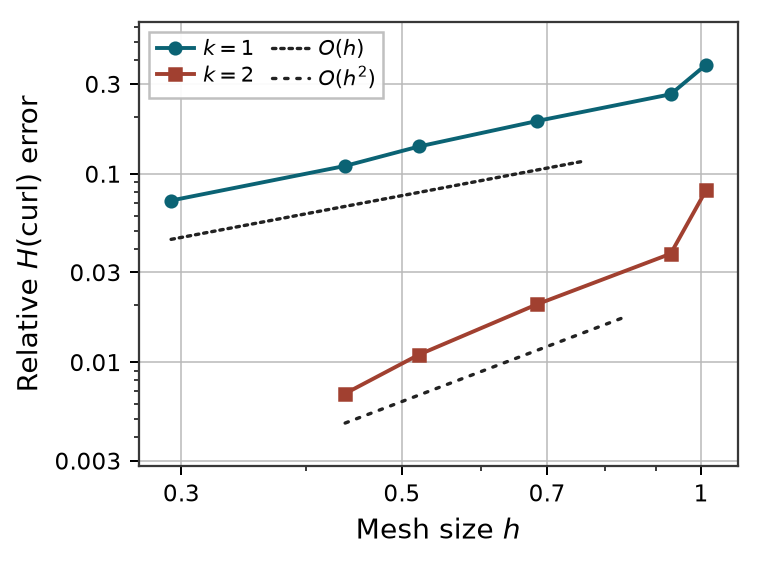}
    \caption{Nonresonant drive, $\omega=1.5$.}
    \label{fig:ball-mesh-nonresonant}
  \end{subfigure}\hfill
  \begin{subfigure}[t]{0.48\linewidth}
    \centering
    \includegraphics[width=\linewidth]{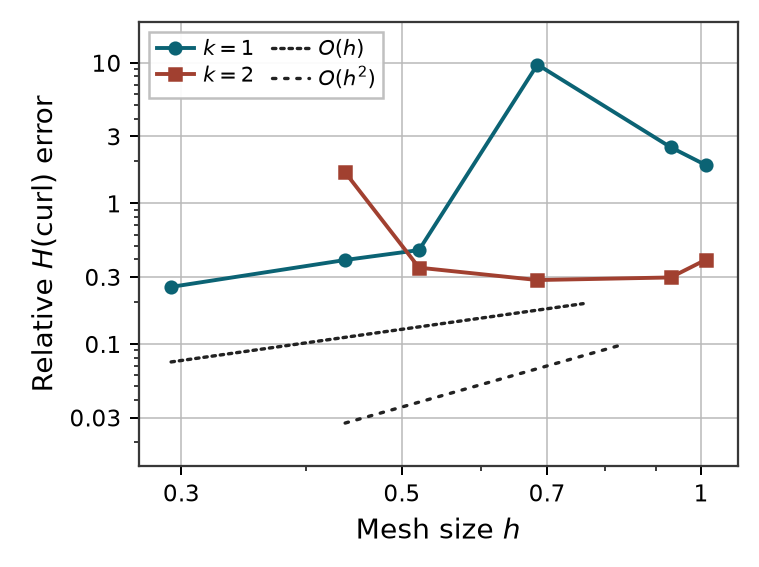}
    \caption{First cavity resonance, $\omega\approx2.74370727$.}
    \label{fig:ball-mesh-resonant}
  \end{subfigure}

  \medskip
  \begin{subfigure}[t]{0.48\linewidth}
    \centering
    \includegraphics[width=\linewidth]{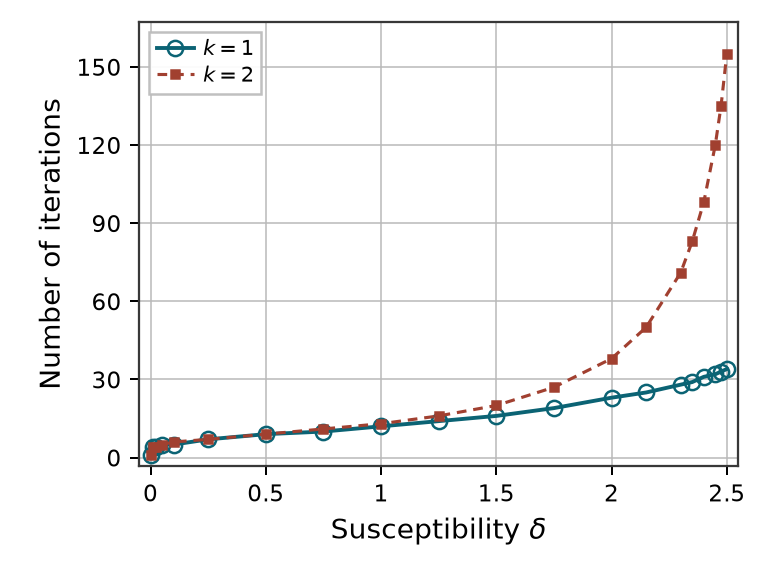}
    \caption{Picard iterations as $\delta$ increases, with $\omega=1$.}
    \label{fig:ball-iterations-delta}
  \end{subfigure}
  \caption{Mesh convergence and iteration counts on the unit ball.
    In (a) and (b) we plot the relative $H(\curl)$ error in the pair of
    electric fields with $\alpha=0.1$ and $\delta=0.001$. The dotted
    lines show $O(h)$ and $O(h^2)$ for comparison. In (c) we vary the
    susceptibility on a fixed mesh for both $k=1$ and $k=2$, keeping
    the boundary data fixed.}
  \label{fig:ball-mesh-convergence}
\end{figure}
The numerical experiments in this section are intended to illustrate the iterative scheme and the error estimates on a smooth domain, and also to probe some extensions of the theory. We begin with the unit ball, where we can choose the exact fields at both frequencies and see how well the finite element method approximates them. We then repeat one of the experiments on two domains with corners. Finally we consider scattering from a bounded nonlinear material surrounded by air. In this last example, we prescribe only an incident wave at the fundamental frequency, so the second
harmonic that we observe must be generated by the material. 

The numerical results were generated using the Python interface to Netgen/NGSolve, version
6.2.2608~\cite{netgen}. We mesh the domains with tetrahedra and use superparametric cubic geometry maps where the
boundary is curved (NGSolve does not have the exact geometry maps in our analysis). For the error studies we use the first family of Nédélec elements~\cite{Nedelec1980} with
$k = 1, 2$ in the notation of Section~\ref{sec:discretization}. Thus $k = 1$ denotes the usual lowest order edge element,
with one degree of freedom on each edge, and $k = 2$ gives $20$ degrees of freedom per tetrahedron.

\subsection{The interior problem}\label{sec:num-ball}

Let $\Omega$ be the unit ball and take $\varepsilon=\mu=1$. We let the
two waves travel in the same direction and choose their electric
polarization parallel to the susceptibility. In particular, let
\[
 d=\frac{(1,-1,0)^T}{\sqrt{2}},\qquad
 \widehat e=\frac{(1,1,1)^T}{\sqrt{3}},\qquad
 \chiTwo=\delta(1,1,1)^T,
\]
where $d$ is the direction of propagation, $\widehat e$ is the common unit polarization of the two fields, and $\delta$ sets the
strength of the susceptibility. For a real amplitude $\alpha>0$, take
\begin{equation}
 E_j(x)=\alpha\widehat e\,\exp\!\bigl(ij\kappa\,d\cdot x\bigr),
 \qquad
 \kappa=\omega\sqrt{1+\sqrt{3}\,\delta\alpha},\qquad j=1,2.
 \label{eq:num-interior-waves}
\end{equation}
The choice of $\kappa$ lets us manufacture a solution using only the
boundary data. Indeed, $d\cdot\widehat e=0$, so
$\curl\curl E_j=j^2\kappa^2 E_j$. Moreover,
\[
 \overline{E_1}\cdot E_2=\alpha^2\exp(i\kappa\,d\cdot x),
 \qquad
 E_1\cdot E_1=\alpha^2\exp(2i\kappa\,d\cdot x).
\]
Since $\kappa^2-\omega^2=\sqrt{3}\,\omega^2\delta\alpha$, these
products give precisely the right-hand sides of
\eqref{eq:SHG-first-2} and \eqref{eq:SHG-second-2}. We prescribe the
tangential traces $f_j=\nu\times E_j$ on the boundary. Throughout the
mesh studies we take $\alpha=0.1$ and $\delta=0.001$.

\begin{figure}[t]
  \centering
  \begin{subfigure}[t]{0.48\linewidth}
    \centering
    \includegraphics[width=\linewidth]{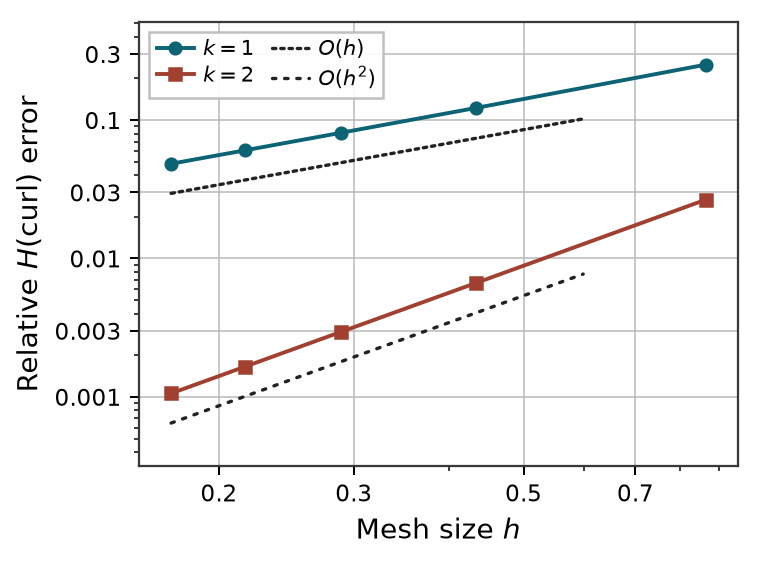}
    \caption{Unit cube $(0,1)^3$.}
    \label{fig:mesh-unit-cube}
  \end{subfigure}\hfill
  \begin{subfigure}[t]{0.48\linewidth}
    \centering
    \includegraphics[width=\linewidth]{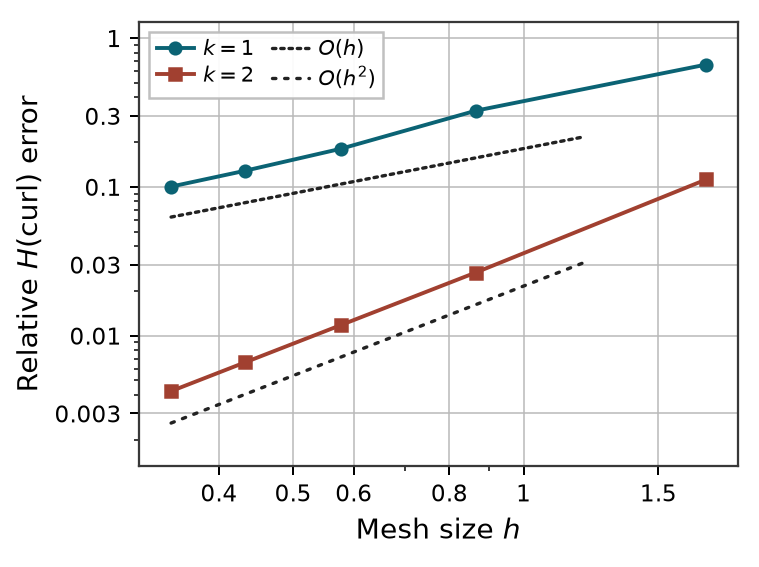}
    \caption{Fichera cube $(-1,1)^3\setminus[0,1)^3$.}
    \label{fig:mesh-fichera-cube}
  \end{subfigure}
  \caption{Relative $H(\curl)$ error in the two electric fields on the
    unit cube and the Fichera cube, with $\omega=1.5$, $\alpha=0.1$ and
    $\delta=0.001$. The dotted lines show $O(h)$ and $O(h^2)$ for
    comparison.}
  \label{fig:cube-mesh-convergence}
\end{figure}

We start the iteration with the two linear solutions obtained by
setting the nonlinear loads to zero. At each subsequent step we solve \eqref{eq:discrete-iteration-first}-\eqref{eq:discrete-iteration-second}, using the preceding pair to evaluate both nonlinear terms.
Thus this is a Picard iteration for the pair, with solutions at the two frequencies
updated simultaneously in the manner of a Jacobi iteration. We stop
when the sum of the $H(\curl)$ norms of the two increments falls below
$10^{-10}$ times the corresponding sum for the initial pair. In the
mesh plots, $h$ is the greatest distance between two vertices of a
tetrahedron in the mesh. On the computational domain, we measure the relative error
\[
 \frac{
              \|E_1-E_{1,h}\|_{H(\curl)}+\|E_2-E_{2,h}\|_{H(\curl)}}
      {\|E_1\|_{H(\curl)}+\|E_2\|_{H(\curl)}}.
\]

We begin with $\omega=1.5$. The first positive cavity frequency of the
unit ball is approximately $2.74370727$, so the fundamental lies below
it and the second harmonic, $2\omega=3$, lies just above it. Both
frequencies satisfy the non-resonance condition~\eqref{eq:nonresonance}.
In Figure~\ref{fig:ball-mesh-nonresonant} the error decreases for $k=1$ and $k=2$, and we obtain an order of convergence of $1.15$ for $k=1$ and $2.25$
for $k=2$. The first-order $H(\curl)$ estimate in
\eqref{eq:nonlinear-error} uses one derivative of $E_j$ and of
$\curl E_j$ in $L^p$, with $3<p\leq6$. For the plane waves
\eqref{eq:num-interior-waves} we have derivatives of every order.
The observed improvement at $k=2$ is consistent with the
best-approximation estimate~\eqref{eq:nonlinear-quasioptimality}. Figure~\ref{fig:cube-mesh-convergence} shows the same test for $\omega=1.5$ on the unit cube and the Fichera cube $(-1,1)^3\setminus [0,1)^3$.

The situation changes when we set $\omega$ equal to the first cavity
frequency, as in Figure~\ref{fig:ball-mesh-resonant}. The prescribed
waves still solve the nonlinear equations. The
linear problem at the fundamental frequency admits a nonzero cavity mode
with zero tangential trace. On a given mesh the discrete cavity
frequency can lie on either side of the driving frequency, and the observed error
is quite sensitive to how close the two are. For example, on the
$k=1$ mesh with $h=0.6845$ we found a discrete frequency of
$2.74365049$. The relative error there is $9.72$, compared with
$2.51$ on the preceding, coarser, mesh and $0.47$ on the next, finer
one. All the discrete iterations in this panel reached the same stopping
tolerance. The example illustrates why a small final increment alone does not control the spatial error.
At the cavity frequency, \eqref{eq:nonresonance} fails, so neither the
error estimate \eqref{eq:nonlinear-error} nor the stopping estimate
\eqref{eq:stopping} applies.

In Figure~\ref{fig:ball-iterations-delta} we fix $\omega=1$ and use
the same mesh of 477 tetrahedra for both degrees. There is a small
point about how we vary $\delta$ here. Changing $\delta$ in
\eqref{eq:num-interior-waves} would also change $\kappa$ and hence the
boundary data. To vary only the material, we keep the traces from
$\alpha=0.1$, $\delta=0.001$ throughout the sweep. At $\delta=0$ the
initial linear solution is already the answer, and our stopping rule
counts one stationary update. At $\delta=1$ we need 12 and 13 updates
for $k=1$ and $k=2$, respectively. By $\delta=2.5$ the counts have
risen to 34 and 155. This growth is consistent with the dependence of
the contraction estimate on $\|\chiTwo\|_{L^\infty}$ in
Theorem~\ref{thm:discrete-existence}. Even the sharp rise for $k=2$
at the right of the plot is compatible with convergence. On this
mesh both iterations reached tolerance at every value tested.

\subsection{The scattering problem}\label{sec:num-scattering}

\begin{figure}[t]
  \centering
  \includegraphics[width=\linewidth]{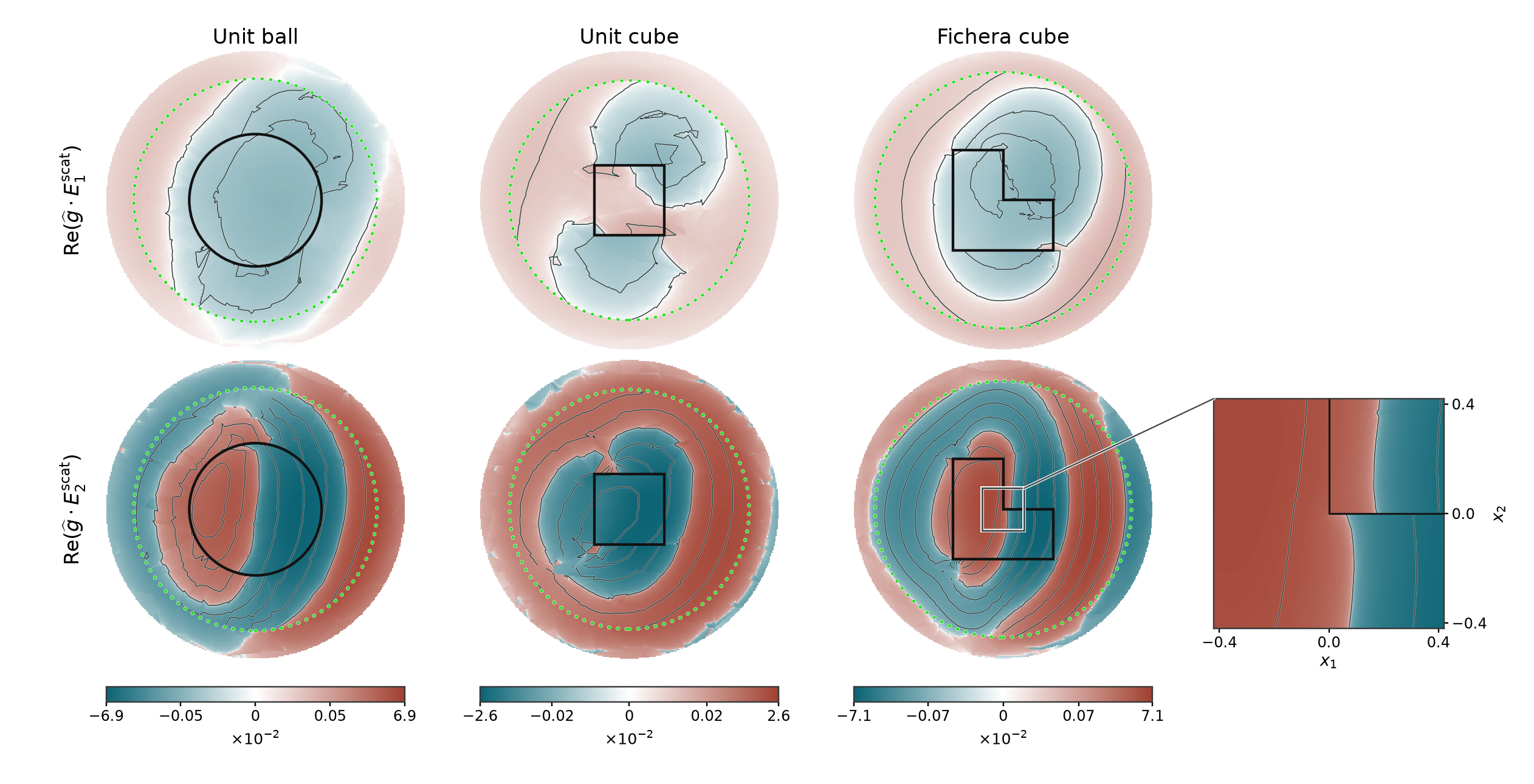}
  \caption{Scattered electric fields at $\omega=1.5$ and $\delta=0.01$.
    From left to right the sections are through the unit ball at $x_3=0$,
    the unit cube at $x_3=0.5$, and the Fichera cube at $x_3=0.25$.
    The top and bottom rows show the real components of $E_1^{\rm scat}$ and $E_2^{\rm scat}$ along the incident polarization $\widehat g$. The thin curves mark levels of the
    phase of $\widehat{g}\cdot E_j^{\rm scat}$ spaced by $\pi/4$.
    The solid black line outlines the material and the dotted green
    circle marks the entrance to the PML. The inset shows the second harmonic near the reentrant edge of the Fichera cube, computed on a locally refined mesh}
  \label{fig:scattering-real-wavefronts}
\end{figure}

It is natural to ask whether the estimates for the interior problem
extend to scattering by a bounded nonlinear material with smooth
boundary. As a first step, we investigate whether the same iteration
can compute the two outgoing fields when only an incident wave is
prescribed. We use the ball as our smooth example and then return to
the unit cube and the Fichera cube ($(-1,1)^3\setminus[0,1)^3$) to see what happens near a material
edge. In each case the material occupies a bounded domain $D$
surrounded by air. We take $\varepsilon=\mu=1$ throughout and set
$\chiTwo=\delta(1,1,1)^T$ in $D$, with
$\chiTwo=0$ outside $D$. Thus an incident wave would pass through the
object undisturbed if we set $\delta=0$. At the fundamental frequency
we send in the plane wave
\[
 \widehat{g}=\frac{(0,1,1)^T}{\sqrt{2}},\qquad
 E_1^{\rm inc}(x)=\sqrt{2}\,\widehat{g}\,\exp(i\omega x_1).
\]
Here $\widehat{g}$ is the unit polarization of the incident wave,
which travels in the positive $x_1$ direction. There is no incident
wave at the second harmonic. Writing
$E_1^{\rm tot}=E_1^{\rm inc}+E_1^{\rm scat}$ for the total fundamental
field, the two scattered fields satisfy
\begin{align}
 \curl\curl E_1^{\rm scat}-\omega^2 E_1^{\rm scat}
   &=\omega^2\chiTwo\bigl(\overline{E_1^{\rm tot}}\cdot E_2^{\rm scat}\bigr)
       &&\text{in }\mathbb R^3, \label{eq:SHG-first-2-sc}\\
 \curl\curl E_2^{\rm scat}-4\omega^2 E_2^{\rm scat}
   &=4\omega^2\chiTwo\bigl(E_1^{\rm tot}\cdot E_1^{\rm tot}\bigr)
       &&\text{in }\mathbb R^3. \label{eq:SHG-second-2-sc}
\end{align}
Both scattered fields satisfy the Silver-M\"uller radiation condition
\[
 \lim_{|x|\to\infty} |x|\Bigl((\curl E_j^{\rm scat})(x)\times\widehat x
                     -ij\omega E_j^{\rm scat}(x)\Bigr)=0,\qquad j=1,2,
\]
where the limit is uniform in $\widehat x=x/|x|$.

We surround each object by a ball of air and truncate the exterior using
a spherical perfectly matched layer (PML). In terms of the fundamental
wavelength $\lambda_1=2\pi/\omega$, the layer starts
$0.2\lambda_1$ beyond the smallest enclosing sphere and has thickness
$0.3\lambda_1$. We impose a perfectly conducting boundary condition on
its outer surface. For these computations we take $\omega=1.5$,
$\delta=0.01$, and $k=1$. We start with both scattered fields equal to
zero and update them simultaneously as before. We sum the $L^2$ norms
of the two increments over the material and the surrounding air, and
divide by the value of this sum at the first update. On all three
geometries this ratio fell below $10^{-8}$ at the sixth update.

As in the interior problem, we can ask how much this count changes
when we increase the susceptibility. For this experiment we kept one
coarser mesh fixed for each cube and started again from zero at each
value of $\delta$. For $\delta=0.01,0.05,0.10,0.20$, in that order,
the unit cube took $5,8,11,21$ updates and the Fichera cube took
$6,10,14,26$. Therefore, we observe that the number of iterates of the method is likely proportional to the size of the susceptibility, as in the case of the interior problem.

Figure~\ref{fig:scattering-real-wavefronts} shows the real component
of each scattered field along $\widehat{g}$. The second harmonic is
appreciably larger than the scattered fundamental. On the physical
part of the ball section, for example, the largest sampled absolute
values are $4.3\times10^{-4}$ for the fundamental and
$6.9\times10^{-2}$ for the second harmonic. It is worth recalling
how the two fields are generated. The incident wave alone drives the
second harmonic at the first update in \eqref{eq:SHG-second-2-sc}.
Only at the next update does that harmonic drive the scattered
fundamental through \eqref{eq:SHG-first-2-sc}. 

The inset shows a feature that we did not see in the manufactured
interior fields. Near the reentrant edge the color changes abruptly
across the horizontal material face $x_2=0$, while it varies
continuously across the vertical face $x_1=0$.
 Let $P_2:=\chiTwo(E_1^{\rm tot}\cdot E_1^{\rm tot})$.
Taking the divergence of \eqref{eq:SHG-second-2-sc} gives
$\divv(E_2^{\rm scat}+P_2)=0$ in distributions. Thus the normal
trace of $E_2^{\rm scat}+P_2$ is continuous across each face, as
is the tangential trace of $E_2^{\rm scat}$. The plotted direction
$\widehat g$ is tangent to $x_1=0$, so the plotted component is
continuous there. On $x_2=0$, $\widehat g$ has a normal component,
so a jump in the normal polarization can be visible.

These computations give preliminary evidence that the iteration can
be used for scattering. We have no exact solution of the coupled
scattering problem against which to measure the mesh error. Even for
a smooth material boundary the nonlinear polarization can jump across
the interface. A natural starting point would therefore be to seek
$W^{1,p}$ estimates for the electric field separately in the material
and in the surrounding air as in \cite{BaoLiZhou2008}. An error analysis for the computation
would also have to account for the truncation by the PML.

\section{Conclusion}\label{sec:conc}
We have analyzed a N\'ed\'elec finite element method for second-harmonic
generation in a smooth bounded domain. The difficulty is that the two
Maxwell equations are coupled through products of the electric fields,
whereas the natural energy norm controls only the fields and their
curls in $L^2$. The discrete $L^p$ estimates developed here allow us to
control these products with constants independent of the mesh size.
When both $\omega$ and $2\omega$ are nonresonant and the boundary data
are sufficiently small relative to the susceptibility, the simultaneous
Picard iteration converges on sufficiently fine meshes. The resulting
electric fields satisfy a best-approximation estimate in $H(\curl)$.
Under the regularity assumed here this gives a first-order error bound,
and the estimate for the iterates also shows how much error remains
from stopping the iteration.  Our numerical results do not use an exact geometry fit and this remains an open problem.

For the smooth manufactured waves we observed approximately first-order
convergence with $k=1$ and second-order convergence with $k=2$ on the
ball, the unit cube, and the Fichera cube. Holding the boundary data
fixed and increasing the susceptibility slowed the iteration, particularly
for $k=2$. The experiment at the first
cavity resonance of the ball illustrates the role of the frequency
assumption particularly well. Every discrete iteration reached the
stopping tolerance, yet on one mesh the relative $H(\curl)$ error
exceeded nine. Close to resonance it would be useful to
know how the distance of each of the two frequencies from the cavity
spectrum enters the stability estimate and the mesh resolution it
requires.

Even on a convex polyhedron, an obtuse edge can prevent
\eqref{eq:continuous-regularity} from holding for any $p>3$. The edge expansions of Costabel and Dauge~\cite{CostabelDauge2000}
describe how scalar singularities enter the Maxwell fields. For example,
on a convex prism with an interior dihedral angle of $5\pi/6$, a linear Maxwell
field can have transverse derivatives of order $r^{-4/5}$, where $r$
is the distance to the edge. This can happen at a nonresonant frequency
with constant coefficients and tangential data admitting a smooth lift. The volume
element contributes a factor of $r$, so these derivatives are locally
in $L^p$ precisely when $p<5/2$. This edge singularity is compatible with $H^1$ but excludes
every $p>3$ needed in our argument. Our manufactured waves extend smoothly through the edges
and vertices of both cubes, so the rates observed there give little
information about this difficulty. A first question is which edge and
vertex geometries admit~\eqref{eq:continuous-regularity} for at least
one $6\geq p>3$. On domains with stronger singularities, a different approach
would possibly be to seek estimates for the quadratic polarization in weighted
Sobolev spaces.

For scattering, Bao, Li and Zhou~\cite[Theorem~2]{BaoLiZhou2008} give an $L^p$ estimate
for the electric field across a smooth material interface. A natural next step would be to establish
$W^{1,p}$ estimates for the electric field separately in the material
and in the surrounding air.
Such estimates could then be used to study how the
finite element approximation and the PML truncations each affect the
computed second harmonic.

\subsubsection*{Acknowledgments.} 
The research of P.M.  was partially supported  U.S. National Science Foundation grant number  DMS- 2607859.

\subsubsection*{Declaration of generative AI and AI-assisted technologies in the manuscript preparation process.}
In preparing this work, the authors used generative artificial intelligence tools, specifically OpenAI’s ChatGPT, to identify potential proof strategies, scrutinize arguments for possible errors or gaps, and refine the exposition. All AI-generated outputs were independently evaluated and treated solely as unverified suggestions. The authors retained full control over all decisions concerning the manuscript and accept complete responsibility for its content.

\bibliographystyle{elsarticle-num}
\bibliography{ref}

@article{AssylbekovZhou2021,
  author  = {Assylbekov, Yernat M. and Zhou, Ting},
  title   = {Inverse problems for nonlinear {Maxwell}'s equations with second harmonic generation},
  journal = {Journal of Differential Equations},
  volume  = {296},
  pages   = {148--169},
  year    = {2021},
  doi     = {10.1016/j.jde.2021.06.002}
}

@article{EGPV26,
author={Ern, A. and Guzmán, J. and Potu, P. and Vohralík, M.},
year=2026,
title={Local ${L}^2$-bounded commuting projections using discrete local problems on {A}lfeld splits},
journal={Foundations of Computational Mathematics},
doi={10.1007/s10208-026-09759-5}
}

@article{AssylbekovZhou2021Kerr,
  author  = {Assylbekov, Yernat M. and Zhou, Ting},
  title   = {Direct and inverse problems for the nonlinear time-harmonic {Maxwell} equations in {Kerr}-type media},
  journal = {Journal of Spectral Theory},
  volume  = {11},
  number  = {1},
  pages   = {1--38},
  year    = {2021},
  doi     = {10.4171/JST/334}
}

@article{Lenoir,
author={M.~Lenoir},
title={Optimal isoparametric finite elements and error estimates
for domains involving curved boundaries}, 
journal={SIAM Journal on Numerical Analysis},
volume=23,
year=1986,
pages={562--580},
doi={10.1137/0723036}
}

@article{DM26,
title = {Analysis of a conforming finite element method for second-harmonic generation scattering},
journal = {Journal of Computational and Applied Mathematics},
volume = {496},
pages = {118353},
year = {2027},
issn = {0377-0427},
doi = {https://doi.org/10.1016/j.cam.2026.118353},
author = {Ansh Desai and Peter Monk},
}

@article{jiang2026,
title = {Linear {CIP-FEM} for nonlinear {H}elmholtz systems at high wavenumbers},
journal = {Computer Methods in Applied Mechanics and Engineering},
volume = {461},
pages = {119136},
year = {2026},
doi = {10.1016/j.cma.2026.119136},
author = {Run Jiang and Peijun Li}
}

@article{CostabelDauge2000,
  author = {Costabel, Martin and Dauge, Monique},
  title = {Singularities of electromagnetic fields in polyhedral domains},
  journal = {Archive for Rational Mechanics and Analysis},
  volume = {151}, number = {3}, year = {2000}, pages = {221--276},
  doi = {10.1007/s002050050197}
}

@article{KozonoYanagisawa,
author={H.~Kozono and T.~Yanagisawa},
title={${L}^r$-variational inequality for vector fields and the
{H}elmholtz--{W}eyl decomposition in bounded domains}, journal={Indiana University Mathematics Journal},
volume=58,
year=2009, 
pages={1853--1920},
doi={ 10.1512/iumj.2009.58.3605}
}

@article{AcostaUhlmann,
author = {Acosta, S. and Uhlmann, G. and Zhai, J.},
title = {Nonlinear Ultrasound Imaging Modeled by a {W}estervelt Equation},
journal = {SIAM Journal on Applied Mathematics},
volume = {82},
number = {2},
pages = {408-426},
year = {2022},
doi = {10.1137/21M1431813}
}

@article{Cakoni3D,
author = {F. Cakoni and N. Hovsepyan and M. Lassas and M. Vogelius},
title = {On the Lack of External Response of a Nonlinear Medium in the Second-Harmonic Generation Process},
journal = {SIAM Journal on Mathematical Analysis},
volume = {57},
number = {2},
pages = {1370-1405},
year = {2025},
doi = {10.1137/24M1669700}
}

@article{DobsonBao,
    author = {G. Bao and D.C. Dobson},
    title = {Second harmonic generation in nonlinear optical films},
    journal = {Journal of Mathematical Physics},
    volume = {35},
    number = {4},
    pages = {1622-1633},
    year = {1994},
    month = {04},
    doi = {10.1063/1.530559}
    }

@book{powers,
title={Fundamentals of nonlinear optics},
author={P. E. Powers and J. W. Haus},
publisher={CRC press},
year={2017},
edition={2nd},
doi = {10.1201/9781315116433}
}

@article{LiQiuXieYu,
author={B.~Li and  W.~Qiu and  Y.~Xie and W.~Yu},
title={Weak discrete maximum principle of isoparametric finite element
methods in curvilinear polyhedra}, 
journal={Mathematics of Computation},
volume=93,
year=2024, 
pages={1--34}, 
doi={10.1090/mcom/3876}
}

@article{BMZ03,
     author = {Gang Bao and Aurelia Minut and Zhengfang Zhou},
     title = {An {${L}^p$} estimate for {Maxwell's} equations with source term},
     journal = {Comptes Rendus. Math\'ematique},
     pages = {365--370},
     year = {2003},
     publisher = {Elsevier},
     volume = {337},
     doi = {10.1016/S1631-073X(03)00301-7}
}

@article{GawlikHolstLicht,
author={E.~S. Gawlik and M.~J. Holst and M.~W. Licht},
title={Local finite element approximation of {S}obolev differential forms},
journal={ESAIM: Mathematical Modelling and Numerical Analysis},
volume=55,
year=2021, 
pages={2075--2099},
doi={10.1051/m2an/2021034}
}

@book{colton+kress,
  title =	 {Inverse Acoustic and Electromagnetic Scattering
                  Theory },
  address =	 {New York},
  author =	 {Colton, David and Kress, Rainer},
  edition =	 {4th},
  publisher =	 {Springer-Verlag},
  year =	 2019
}

@misc{Assylbekov2016Maxwell,
  author        = {Assylbekov, Yernat M.},
  title         = {A note on time-harmonic {Maxwell} equations on {Riemannian} manifolds},
  year          = {2016},
  eprint        = {1612.03498},
  archiveprefix = {arXiv},
  primaryclass  = {math.AP},
  doi           = {10.48550/arXiv.1612.03498}
}

@article{BaoLiZhou2008,
  author  = {Bao, Gang and Li, Ying and Zhou, Zhengfang},
  title   = {{$L^p$} estimates of time-harmonic {Maxwell}'s equations in a bounded domain},
  journal = {Journal of Differential Equations},
  volume  = {245},
  number  = {12},
  pages   = {3674--3686},
  year    = {2008},
  doi     = {10.1016/j.jde.2008.03.004}
}

@article{Nedelec1980,
  author  = {N{\'e}d{\'e}lec, Jean-Claude},
  title   = {Mixed finite elements in {$\mathbb{R}^3$}},
  journal = {Numerische Mathematik},
  volume  = {35},
  number  = {3},
  pages   = {315--341},
  year    = {1980},
  doi     = {10.1007/BF01396415}
}

@book{Monk2003,
  author    = {Monk, Peter},
  title     = {Finite Element Methods for {Maxwell}'s Equations},
  publisher = {Oxford University Press},
  address   = {Oxford},
  year      = {2003},
  doi       = {10.1093/acprof:oso/9780198508885.001.0001}
}

@article{Hiptmair2002,
  author  = {Hiptmair, Ralf},
  title   = {Finite elements in computational electromagnetism},
  journal = {Acta Numerica},
  volume  = {11},
  pages   = {237--339},
  year    = {2002},
  doi     = {10.1017/S0962492902000041}
}

@article{netgen,
author={J. Sch\"oberl},
title={{NETGEN} - {A}n advancing front {2D/3D}-mesh generator based on abstract rules},
journal={Computing and Visualization in Science}, 
volume=1,
year=1997,
pages={41-52},
doi={10.1007/s007910050004},
note={NGSolve available at \href{http://ngsolve.org}{http://ngsolve.org}}
}
\end{document}